\documentclass[11pt,a4paper]{article}

\usepackage[T1]{fontenc}
\usepackage[utf8]{inputenc}
\usepackage{lmodern}
\usepackage[margin=1in]{geometry}
\usepackage{amsmath,amssymb,amsthm}
\usepackage{graphicx}
\usepackage{microtype}
\usepackage{authblk}
\usepackage[numbers,sort&compress]{natbib}
\usepackage[hidelinks]{hyperref}

\theoremstyle{plain}

\newtheorem{theorem}{Theorem}[section]
\newtheorem{lemma}[theorem]{Lemma}
\newtheorem{proposition}[theorem]{Proposition}
\newtheorem{corollary}[theorem]{Corollary}
\theoremstyle{definition}
\newtheorem{remark}[theorem]{Remark}
\newtheorem{definition}[theorem]{Definition}

\newcommand{\R}{\mathbb R}
\newcommand{\E}{\mathbb E}

\newcommand{\tr}{\operatorname{tr}}

\newcommand{\cE}{{\mathcal E}_d}
\newcommand{\cS}{\mathcal S_d}
\newcommand{\cQ}{\mathcal Q_d}
\newcommand{\cO}{\mathcal O(d)}
\newcommand{\op}{\mathrm{op}}

\newcommand{\Law}{\mathcal L}
\newcommand{\F}{\mathcal F}

\title{A Transport Metric for Elliptical Barycenters:\\
Approximation, Convexity, and Statistical Estimation}

\author[1]{Eustasio del Barrio\thanks{\href{mailto:eustasio.delbarrio@uva.es}{\texttt{eustasio.delbarrio@uva.es}}}}
\author[1]{Carlos Matr\'an\thanks{\href{mailto:carlos.matran@uva.es}{\texttt{carlos.matran@uva.es}}}}
\author[1]{David Rodr\'iguez-V\'itores\thanks{\href{mailto:david.rodriguez.vitores@uva.es}{\texttt{david.rodriguez.vitores@uva.es}}}}
\affil[1]{Universidad de Valladolid and IMUVA, Spain}

\date{}

\begin{document}
\maketitle

\begin{abstract}
The common-direction radial coupling between elliptical distributions provides a simple upper bound for quadratic Wasserstein transport, but its use as a geometry for averaging distributions has not been developed. We study the cost of this coupling after Bures--Wasserstein alignment and show that its square root defines a metric $D$ on the closure of the elliptical model, including distributions with singular covariance matrices.
For elliptical distributions with different radial laws, the Wasserstein distance is generally not available in closed form, and the Wasserstein barycenter need not remain elliptical. We therefore use $D$ to define a tractable barycenter that preserves ellipticity while allowing the radial law to vary.
Its $D$-objective reduces to a concave maximization over trace-one covariance matrices: one positive definite input ensures a unique positive definite solution, and every positive definite numerical iterate admits an explicit global objective-error bound.
We also derive bounds relative to the elliptically constrained Wasserstein optimum. For fixed positive definite inputs, local
Lipschitz stability yields root-$n$ convergence of the estimated
barycenter in $D$ under explicit radial regularity assumptions. An exact nonelliptical Wasserstein midpoint and reproducible experiments illustrate the effects of model restriction, transport approximation, numerical optimization, and statistical estimation. 
\end{abstract}


\section{Introduction}

Elliptical distributions provide a flexible model for multivariate data in which dependence and marginal tail behavior can vary separately through a covariance matrix and a radial distribution. Suppose that several populations are described by elliptical laws and that one wishes to construct a representative, or average, distribution. Averaging covariance matrices alone ignores differences in radial behavior, while imposing a common radial family rules out precisely the type of heterogeneity that may distinguish the populations. Our objective is therefore to average elliptical distributions while allowing both covariance structure and radial profile to vary.

Quadratic optimal transport is a natural framework for this problem because
it compares distributions in the geometry of the observation space and
provides a canonical notion of barycenter. For elliptical distributions sharing
a common standardized radial generator, the squared Wasserstein distance has a simple
closed form: it is the sum of the squared distance between the means and the squared
Bures--Wasserstein distance between the covariance matrices
\cite{Gelbrich1990,MuzellecCuturi2018}. This tractability is lost when the
radial generators differ. In addition, the Wasserstein barycenter of elliptical
distributions need not itself be elliptical; related examples were observed
numerically by Chen and Zhang \cite{ChenZhang2025}, and we give below an exact
bounded-support example for which every interior point of the Wasserstein
geodesic is nonelliptical.

 Throughout, $W_2$ denotes the $2$-Wasserstein distance on
the space of probability measures with finite second moments (see \eqref{eq:L2_Wass}). If the
representative distribution is required to remain within the
elliptical model, the natural population target is therefore the constrained
Wasserstein barycenter
\begin{equation}
V_W^{\mathcal E}
=
\inf_{P\in\mathcal E_d}
\sum_{j=1}^N \lambda_j W_2^2(P,P_j),
\qquad
\lambda_j>0,\quad \sum_{j=1}^N\lambda_j=1,
\label{eq:target}
\end{equation}
where $\mathcal E_d$ denotes the elliptical model considered in this paper.
This is different from the unrestricted Wasserstein barycenter: the
elliptical constraint is part of the statistical modeling problem. However,
\eqref{eq:target} is difficult to evaluate when the radial generators differ,
because even the pairwise Wasserstein distances are generally unavailable in
closed form.

The absence of a general formula for elliptical transport with different radial laws was highlighted in Wong's question \cite[Section~8, Question~2]{sei2025open}. He gives an elementary
upper bound based on a common-direction radial coupling after Bures alignment and asks for a radial-sensitive improvement of the Gelbrich lower bound.
 Recent work of Ansari and R\"uschendorf \cite{AnsariRuschendorf2026} gives an exact Bures-aligned decomposition of the quadratic Wasserstein distance between positive definite elliptical distributions with different standardized radial laws. The remaining term is a covariance-weighted transport problem between standardized spherical laws. They further reduce this problem to transport between the block radii associated with the distinct eigenspaces of the Bures matrix and derive sharp lower and upper bounds from nested spectral projections and Knothe--Rosenblatt couplings.   Our purpose is different. We retain the elementary common-direction radial coupling after Bures alignment. Although this coupling is generally not optimal, its closed-form cost,
whose cross term factors into radial and covariance components,
makes it particularly useful for the present problem. We show that the square root of this cost defines a metric $D$ on the closure of the elliptical model, including singular covariance matrices, and that \( W_2(P,Q)\le D(P,Q). \) Thus $D$ is not an arbitrary sum of covariance and radial discrepancies: it is the cost of an explicitly constructed admissible coupling. We also extend the Bures-aligned weighted-transport representation to singular covariances and use it to identify when the common-direction coupling is exact and to control its approximation error.

 Our main contribution is the barycenter theory generated by this metric. The corresponding Fr\'echet barycenter remains within the elliptical model while allowing its radial law to vary. After eliminating location, radial quantile, and overall covariance scale, the problem reduces to maximizing a concave function over the compact set of trace-one positive semidefinite matrices. If at least one input covariance is positive definite, the solution is unique and positive definite. We also obtain an explicit global objective-error bound for every positive definite numerical iterate and a spectral solution when the input covariance matrices commute. Bounds comparing the resulting $D$-barycenter with the elliptically constrained Wasserstein target quantify the loss induced by the surrogate geometry.

 A second contribution concerns statistical estimation. In applications, the input elliptical distributions are themselves estimated from samples. Estimation under $D$ reduces to ordinary mean and covariance estimation together with estimation of a one-dimensional radial quantile function. This gives strong consistency under finite second moments and root-sample-size rates under explicit additional regularity conditions. Local curvature of the barycenter objective then transfers these input rates to the estimated barycenter: for fixed positive definite population inputs, the barycenter has root-$n$ metric error and $n^{-1}$ population objective regret. This avoids the dimension-dependent exponent of the unrestricted empirical Wasserstein distance by exploiting the elliptical structure, although the constants may still depend on the dimension and covariance conditioning.

 The resulting framework separates three questions: the pairwise approximation of Wasserstein transport by the common-direction coupling, the numerical solution of the reduced barycenter problem, and the statistical estimation of its population inputs. We give separate bounds for these three sources of error. We do not assume, or claim in general, that the $D$-barycenter coincides with the elliptically constrained Wasserstein barycenter.\\

\noindent
\textbf{Related work.}
The stochastic representation of elliptical laws is classical
\cite{Cambanis1981}. Gelbrich's covariance lower bound and the fixed-generator geometry are the starting point \cite{Gelbrich1990}; positive and radial transport transformations have also been studied by Cuesta-Albertos,
R\"uschendorf and Tuero-D\'iaz \cite{Cuesta1993}.  Most directly related to the pairwise transport component of the present paper is the recent preprint of Ansari and R\"uschendorf \cite{AnsariRuschendorf2026}. For positive definite covariance matrices, they give the same Bures-aligned decomposition into the Gelbrich term and a covariance-weighted transport problem between standardized spherical laws. They then identify this residual problem exactly with a weighted transport problem between Dirichlet block-radius distributions. The elementary common-direction upper bound they discuss, already stated by Wong \cite{sei2025open}, is the coupling cost used here to define $D$, {while their nested-projection argument yields sharper projected-radial lower bounds.} They also derive sharper upper bounds through conditionally comonotone Knothe--Rosenblatt couplings. Our focus is instead on the metric generated by the elementary coupling, its extension to singular covariances, and the resulting barycenter, optimization, and statistical theory.

The general barycenter theory and location--scatter fixed-point methods are developed in
\cite{AguehCarlier2011,Alvarez2016}. Puccetti, R\"uschendorf and Vanduffel
\cite{Puccetti2020} discuss optimal multicouplings, including the difficulty
created by changing radial components. Radial-family barycenters are treated
in \cite{GhaffariWalker2023,ChenZhang2025}; Chen and Zhang \cite{ChenZhang2025} also give numerical
examples of nonelliptical barycenters. Our analytic example supplies a direct
proof in an exact-transport regime.

Our matrix arguments use Bures--Wasserstein and Procrustes geometry
\cite{Bhatia2019}.
The central new ingredient in the barycenter analysis is the global concavity
of the radial-quantile-reduced objective, including for noncommuting covariances,
together with the resulting optimization and statistical stability results.
Quantile regularity is drawn
from one-dimensional empirical transport theory \cite{BobkovLedoux2019},
and the dependence induced by estimated Mahalanobis radii is consistent with
the radius-process perspective of \cite{GarciaGordaliza2005}. We use a direct
coupling bound rather than treating fitted radii as independent observations.

{The remaining sections of the paper are organized as follows. Section 2 introduces the transport metric and compares it with the Wasserstein distance. Section 3 develops the corresponding barycenter problem, including its convex reduction and computable error bounds. Sections 4 and 5 treat statistical estimation and examples.}

\section{From an admissible transport to a distance}
\label{sec:metric}

\subsection{Model and notation}
 Throughout, we work on the Euclidean space $\mathbb R^d$, with $d\ge2$. Several norms are used below: $\|\cdot\|$ denotes the Euclidean norm, $\|\cdot\|_2$ the $L^2$ norm, $\|\cdot\|_{\op}$ the operator norm, and $\|\cdot\|_F$ the Frobenius norm. For symmetric matrices, $A\succeq0$ and $A\succ0$ mean that $A$ is positive semidefinite and positive definite, respectively; more generally, $A\succeq B$ and $A\succ B$ mean that $A-B$ is semidefinite and positive semidefinite, respectively.
For Borel probabilities, $P$ and $Q$, with finite second moment, the $L_2$-Wasserstein distance $W_2(P,Q)$ is defined by
\begin{equation}\label{eq:L2_Wass}
W_2^2(P,Q):=\min_{\pi\in\Pi(P,Q)}\int \|x-y\|^2\pi(dx,dy),
\end{equation}
where $\Pi(P,Q)$ denotes the set of Borel probabilities on $\mathbb{R}^d\times\mathbb{R}^d$ with marginals $P$ and $Q$, respectively.
Two related quantities, defined below, are the Bures distance $d_B$ between covariance matrices and the Gelbrich (or Bures-Wasserstein) distance $G$.

 Motivated by the stochastic representation of elliptically contoured distributions
(see \cite{Cambanis1981}), we define $\mathcal E_d$ as the class of laws on $\mathbb R^d$
with finite second moment that admit a representation of the form
\begin{equation}
 X=\mu+\Sigma^{1/2}RU,\qquad
 U\sim\operatorname{Unif}(\mathbb S^{d-1}),\quad R\perp U,
 \quad R\ge0,\quad \E R^2=d.
 \label{eq:model}
\end{equation}
Here, $\mu\in\mathbb{R}^d$, $\Sigma \succeq 0$ , while $R\perp U$ means that $R$ and $U$ are independent. The normalization removes the scale ambiguity between scatter and radius:
since $\E U=0$ and $\E UU^\top=I_d/d$, the mean is $\mu$ and the covariance
is $\Sigma$. If $q$ is the quantile of $R$, its admissible values form
\[
 \cQ=\{q\in L^2(0,1):q\ge0,\ q\text{ left-continuous and nondecreasing},\ \|q\|_2^2=d\}.
\]
We {observe that}
\[
 \mathcal E_d
 =
 \left\{
 \Law\bigl(\mu+\Sigma^{1/2}q(W)U\bigr):
 \mu\in\mathbb R^d,\ \Sigma\succeq0,\ q\in\cQ
 \right\},
\]
where $W\sim\operatorname{Unif}(0,1)$ is independent of $U\sim \operatorname{Unif}(\mathbb S^{d-1})$.
For $\Sigma\ne0$, the normalized radial law is identifiable even if the
covariance is singular. Indeed, the characteristic function has the form
$e^{it^\top \mu}\psi(t^\top\Sigma t)$. Evaluating it along a direction of
positive variance determines $\psi$ on $[0,\infty)$, and hence determines
the ambient spherical law and its radius.
Note that for singular $\Sigma$, the laws in $\mathcal E_d$ are affine transforms of projections of $d$-dimensional spherical laws.
Thus $\mathcal E_d$ does not contain every elliptical law supported on a lower-dimensional subspace; the class $\cE$ is the closure of the full-rank ambient-$d$ model.
{Proposition~\ref{prop:closure}} establishes closure and existence for the constrained Wasserstein problem.

 For $P\in\mathcal{E}_d$ we write $\mu_P$, $\Sigma_P$ and $q_P$ for its mean  vector, covariance matrix and normalized radial quantile, respectively.  If $\Sigma_P=0$, then $P$ is a point mass and we choose any
$q_P\in\cQ$; the quantities defined below as distances between the original
laws will not depend on this choice. We also denote by $P_0=\Law(R_PU)$ the corresponding
spherical law with covariance $I_d$, where $R_P$ has
quantile $q_P$ and is independent of $U$.
We define
\begin{equation}
C_{PQ}=(\Sigma_P^{1/2}\Sigma_Q\Sigma_P^{1/2})^{1/2},\quad \kappa_{PQ}=
\tr C_{PQ},\quad d_B^2(\Sigma_P,\Sigma_Q) =\tr\Sigma_P+\tr\Sigma_Q-2\kappa_{PQ}.
\label{eq:bures}
\end{equation}
The matrix $C_{PQ}$ plays a relevant role in the work. It is a similarity term between covariance matrices, while the scalar $\kappa_{PQ}$, {its} trace, is often named the fidelity term appearing in the Bures--Wasserstein distance (see \cite{Bhatia2019}).
Set
$$ \rho_{PQ}=\frac{\langle q_P,q_Q\rangle}{d},\qquad
 \delta_{PQ}=\|q_P-q_Q\|_2,\qquad
 G^2(P,Q)=\|\mu_P-\mu_Q\|^2+d_B^2(\Sigma_P,\Sigma_Q).$$
Nonnegativity, monotonicity, and normalization give $0<\rho_{PQ}\le1$
and $\delta_{PQ}^2=2d(1-\rho_{PQ})$. Also
$W_2(P_0,Q_0)=\delta_{PQ}$: every coupling satisfies
$\|z-w\|\ge|\|z\|-\|w\||$, and equality is attained by coupling
the radii monotonically and using the same independent direction.

\subsection{An admissible transport and its quadratic cost}
Suppose $\Sigma_P,\Sigma_Q\succ0$ and $P$ is absolutely continuous.
Let $\tau$ be the monotone transport from $R_P$ to $R_Q$, and define
\[
 T_0(z)=\frac{\tau(\|z\|)}{\|z\|}z,\qquad
 T_B=\Sigma_P^{-1/2}C_{PQ}\Sigma_P^{-1/2}.
\]
The map $T_0$ transports the standardized spherical laws, while $T_B$
is the positive covariance transport, satisfying
$T_B\Sigma_PT_B=\Sigma_Q$. Combining these two operations suggests to consider the map
\begin{equation}
 \widetilde T(x)
 =\mu_Q+\Sigma_P^{-1/2}C_{PQ}
       T_0\bigl(\Sigma_P^{-1/2}(x-\mu_P)\bigr)
 =\mu_Q+\frac{\tau(r(x))}{r(x)}T_B(x-\mu_P),
 \label{eq:map}
\end{equation}
where $r(x)=\|\Sigma_P^{-1/2}(x-\mu_P)\|$. The value at $r=0$
is immaterial under the present absolute-continuity assumption.

The following proposition gives the cost of the common-direction
radial coupling underlying the upper bound stated by Wong
\cite{sei2025open} and discussed in
\cite{AnsariRuschendorf2026}. {As emphasized in \cite{AnsariRuschendorf2026}, this is generally not the sharpest bound of this kind}, since radial rearrangement and covariance alignment need not yield an optimal coupling, and spectral block-radius couplings can improve its cost. However, this elementary cost
retains a separable form that is particularly useful for
barycenter construction.

\begin{proposition}\label{prop:transport-cost}
The map \eqref{eq:map} pushes $P$ forward to $Q$, and its quadratic cost is
\begin{align}
 \E\|X-\widetilde T(X)\|^2
 &=\|\mu_P-\mu_Q\|^2+\tr\Sigma_P+\tr\Sigma_Q
                       -2\rho_{PQ}\kappa_{PQ}=G^2(P,Q)+\frac{\kappa_{PQ}}d\delta_{PQ}^2.
 \label{eq:transport-cost}
\end{align}
\end{proposition}
\begin{proof}
First verify the target marginal. Put $A=\Sigma_P^{1/2}$ and
$L=\Sigma_P^{-1/2}C_{PQ}$. Then
\(
 LL^\top=\Sigma_Q.
\)
Consequently $L=\Sigma_Q^{1/2}O$ for an orthogonal matrix $O$.
If $X=\mu_P+AZ$ with $Z\sim P_0$, then
$\widetilde T(X)=\mu_Q+LT_0(Z)$. Since $T_0(Z)\sim Q_0$ and
$Q_0$ is invariant under orthogonal transformations, this has law $Q$.

For the cost calculation, write $Z=RU$, where $R$ has
quantile $q_P$ and is independent of $U$, and set $S=\tau(R)$. The pair $(R,S)$ is independent of $U$,
$\E R^2=\E S^2=d$, and
$\E (RS)= \langle q_P, q_Q\rangle = d\rho_{PQ}.$
Then
$X=\mu_P+ARU$ and $\widetilde T(X)=\mu_Q+LSU.$
The two centered marginal second moments are $\tr\Sigma_P$ and
$\tr\Sigma_Q$. For the cross term, using that
$A^\top L=C_{PQ}$,
\[
 \E[(ARU)^\top(LSU)]
 =\E[RS]\,\E[U^\top C_{PQ}U]
 =\rho_{PQ}\tr C_{PQ}.
\]
Expanding the squared norm gives the first expression in
\eqref{eq:transport-cost}. The second follows from $2(1-\rho_{PQ})=\delta_{PQ}^2/d$.
\end{proof}

\subsection{{From the coupling cost to a metric}}

Although the map \eqref{eq:map} requires positive definite
covariances, its cost 
contains no inverse covariance. Its formula therefore
remains well defined for positive semidefinite matrices,
motivating the study of its square root as a metric on
$\mathcal E_d$.

\begin{definition}
For $P,Q\in\cE$, define
\begin{align}
 D(P,Q)
 &:=\Bigl(
 \|\mu_P-\mu_Q\|^2+\tr\Sigma_P+\tr\Sigma_Q
 -2\rho_{PQ}\kappa_{PQ}
 \Bigr)^{1/2}
 =\Bigl(
 G^2(P,Q)+\frac{\kappa_{PQ}}d\delta_{PQ}^2
 \Bigr)^{1/2}.
 \label{eq:D}
\end{align}
If either covariance matrix is zero, $\kappa_{PQ}=0$,
so the arbitrary radial representation of that point
mass has no effect on the definition.
\end{definition}

We first show that $D^2$ retains the coupling interpretation
of Proposition~\ref{prop:transport-cost} throughout $\cE$,
including for singular covariances and atomic radial laws.

\begin{lemma}
\label{lem:coupling}
For every $P,Q\in\cE$, there exists
$O_{PQ} \in \mathcal O(d)$ satisfying
$\Sigma_P^{1/2}\Sigma_Q^{1/2}O_{PQ}=C_{PQ}.$
Then, if  $W\sim\operatorname{Unif}(0,1)$ and
$U\sim\operatorname{Unif}(\mathbb S^{d-1})$ are independent,
\begin{equation}
 X=\mu_P+q_P(W)\Sigma_P^{1/2}U,\qquad
 Y=\mu_Q+q_Q(W)\Sigma_Q^{1/2}O_{PQ}U
 \label{explcoupling}
\end{equation}
defines a coupling of $P,Q$ with
$\E\|X-Y\|^2=D^2(P,Q).$
Thus, $W_2(P,Q)\le D(P,Q)$.
\end{lemma}

\begin{proof}
Take a full singular value decomposition
$\Sigma_P^{1/2}\Sigma_Q^{1/2}=U_1S_1V_1^\top$.
Then $O_{PQ}=V_1U_1^\top$ satisfies
\[
 \Sigma_P^{1/2}\Sigma_Q^{1/2}O_{PQ}
 =U_1S_1U_1^\top=C_{PQ},
\]
including when the covariances are singular.
Spherical symmetry gives $X\sim P$ and $Y\sim Q$.
The cost calculation follows the same lines as
Proposition~\ref{prop:transport-cost}; see also
\cite[Section~2.2]{AnsariRuschendorf2026} for the
positive definite case. Indeed, independence gives
\(
 \E(\langle X-\mu_P,Y-\mu_Q\rangle)
 =\langle q_P,q_Q\rangle\,\E[U^\top C_{PQ}U]
 =\rho_{PQ}\kappa_{PQ},
\)
and expanding the squared norm yields
\[
 \E\|X-Y\|^2
 =\|\mu_P-\mu_Q\|^2+\tr\Sigma_P+\tr\Sigma_Q
 -2\rho_{PQ}\kappa_{PQ}
 =D^2(P,Q).
\]
The definition of $W_2$ gives the claimed inequality.
\end{proof}

We next express $D$ through minimization over orthogonal
alignments. This representation will provide the comparison
needed to prove the triangle inequality.

\begin{lemma}
\label{lem:procrustes}
For all $P,Q\in\cE$,
\begin{equation}
 D^2(P,Q)=\|\mu_P-\mu_Q\|^2+
 \min_{O\in\cO}\frac1d\int_0^1
 \|q_P(w)\Sigma_P^{1/2}
   -q_Q(w)\Sigma_Q^{1/2}O\|_F^2\,dw,
 \label{eq:lift}
\end{equation}
and the matrix $O_{PQ}$ in Lemma~\ref{lem:coupling} attains
the minimum.
\end{lemma}

\begin{proof}
For any $O\in\cO$, expansion and integration give
\begin{align*}
 \frac1d\int_0^1
 \|q_P(w)\Sigma_P^{1/2}
   -q_Q(w)\Sigma_Q^{1/2}O\|_F^2\,dw=
 \tr\Sigma_P+\tr\Sigma_Q
 -2\rho_{PQ}\tr(\Sigma_P^{1/2}\Sigma_Q^{1/2}O).
\end{align*}
The orthogonal Procrustes identity
\cite[Theorem~1]{Bhatia2019} gives
\(
 \max_{O\in\cO}
 \tr(\Sigma_P^{1/2}\Sigma_Q^{1/2}O)
 =\kappa_{PQ},
\)
with equality at $O_{PQ}$. Since $\rho_{PQ}>0$,
minimizing the integral and adding the mean term
proves \eqref{eq:lift}.
\end{proof}

\begin{remark}
    Lemma \ref{lem:procrustes} gives to $O_{PQ}\in \cO$ the sense of optimal alignment to the coupling representation \eqref{explcoupling} in Lemma \ref{lem:coupling}: For any $O\in \cO$, let $Y_O:=\mu_Q+q_Q(W)\Sigma_Q^{1/2}OU;$  obviously $\mathcal L(Y_O)=Q$ for every $O\in \cO$. The coupling $(X,Y)$ in \eqref{explcoupling} is just $(X,Y_{O_{PQ}}),$ and verifies:
    \begin{equation}\label{coupproc}
        D^2(P,Q)=\E\|X-Y_{O_{PQ}}\|^2= \min_{O\in\cO}\E\|X-Y_O\|^2 .
    \end{equation}
\end{remark}

The  preceding results allow us to establish the metric
property of $D$. The bound $W_2\le D$ in
Lemma~\ref{lem:coupling} immediately gives separation,
whereas the optimality given in (\ref{coupproc}) of the coupling representation  allows us to prove the triangle
inequality by composing alignments and applying
Minkowski's inequality.

\begin{theorem}
\label{thm:metric}
$D$ is a metric on $\cE$.
\end{theorem}

\begin{proof}
Nonnegativity, symmetry, and $D(P,P)=0$ follow directly
from the definition. By Lemma~\ref{lem:coupling},
$D(P,Q)=0$ implies $W_2(P,Q)=0$, hence $P=Q$.
It remains to prove the triangle inequality.
For $P,Q,R\in\cE$, choose optimal orthogonal alignments
$O_1$ for $(P,Q)$ and $O_2$ for $(Q,R)$ in
Lemma~\ref{lem:procrustes}.
Let $W\sim\operatorname{Unif}(0,1)$ be independent of
$U\sim\operatorname{Unif}(\mathbb S^{d-1})$, and define
\[
 \begin{aligned}
 X=\mu_P+q_P(W)\Sigma_P^{1/2}U, \qquad 
 Y=\mu_Q+q_Q(W)\Sigma_Q^{1/2}O_1U, \qquad 
 Z=\mu_R+q_R(W)\Sigma_R^{1/2}O_2O_1U.
 \end{aligned}
\]
The optimality of $O_1$ gives
$\|X-Y\|_{2}=D(P,Q)$.
Since $O_1U$ is again a uniform direction independent
of $W$, the optimality of $O_2$ similarly gives
$\|Y-Z\|_{2}=D(Q,R)$.
The product $O_2O_1$ is an admissible alignment for
$(P,R)$. Therefore, \eqref{coupproc} {and Minkowski's inequality give}
$$D(P,R)
\le \|X-Z\|_{2}\le \|X-Y\|_{2}+\|Y-Z\|_{2}=D(P,Q)+D(Q,R) .$$
{This} proves the triangle inequality, and hence, $D$ is a metric.
\end{proof}

By Gelbrich's lower bound \cite{Gelbrich1990} and
Lemma~\ref{lem:coupling},
\(
G(P,Q)\le W_2(P,Q)\le D(P,Q).
\)
Moreover, if the standardized radial laws agree, then
$\delta_{PQ}=0$ and $D(P,Q)=G(P,Q)$, so equality holds
throughout.

\begin{remark}[Couplings at singular covariance]
The inverse-free coupling extends the metric, but does not justify replacing
the inverses in \eqref{eq:map} by pseudoinverses. A singular source can lose
latent directions needed by the target; a deterministic map need not realize
the proposed coupling. The coupling and Procrustes formulations remain valid
without resolving this map question. In particular,
$\Sigma\mapsto\Sigma+\varepsilon I_d$ approximates a singular model in
$D$ while keeping its radial quantile fixed.
\end{remark}

\begin{remark}[Why not use a decoupled product metric?]
\label{rem:productmetric}
For any similarity $S(x)=b+cOx$, with $c\ne0$ and $O$
orthogonal, $D(S_\#P,S_\#Q)=|c|D(P,Q)$.
For laws in $\cE$ with nonzero covariance, the alternative
metric
\[
(P,Q) \mapsto
\Bigl(
\|\mu_P-\mu_Q\|^2
+d_B^2(\Sigma_P,\Sigma_Q)
+\|q_P-q_Q\|_2^2
\Bigr)^{1/2}
\]
lacks this scaling property, since its radial term is
unchanged by dilation. The weight $\kappa_{PQ}/d$ in
\eqref{eq:D} gives $D$ the same spatial scaling as $W_2$,
motivating its use in geometric problems such as the elliptical barycenter studied
below.
\end{remark}

The next result makes precise the closure statement in the model
definition and shows that $D$ and $W_2$ give the same notion of
convergence on $\cE$. It also establishes existence for the
constrained Wasserstein problem \eqref{eq:target}.
We recall that convergence in $W_2$ is equivalent to weak convergence together with convergence of second moments; see \cite[Proposition 7.1.5]{AmbrosioGigliSavare2008}. For distributions in $\mathcal E_d$, the proof of the following result also yields a characterization of $W_2$ convergence in terms of the model parameters. If $P_n,P\in\mathcal E_d$ and $\Sigma_P\neq0$, then $W_2(P_n,P)\longrightarrow0$ if and only if
$$
\mu_{P_n}\longrightarrow\mu_P,\quad
\Sigma_{P_n}\longrightarrow\Sigma_P,\quad \text{and} \quad  
q_{P_n}\longrightarrow q_P\quad\text{in }L^2(0,1).
$$
Equivalently, the last condition may be replaced by weak convergence of the normalized radial laws, since all of them have second moment $d$. If $\Sigma_P=0$, the radial law is not identifiable and $W_2(P_n,P)\to0$ is characterized simply by $\mu_{P_n}\to\mu_P$ and $\Sigma_{P_n}\to0$.

\begin{proposition}
\label{prop:closure}
Let $\mathcal E_d^+=\{P\in\cE:\Sigma_P\succ0\}$.
Then:
\begin{enumerate}
\item[(i)]
The class $\cE$ coincides with the $W_2$-closure of
$\mathcal E_d^+$.
\item[(ii)]
The metrics $D$ and $W_2$ induce the same topology on
$\cE$ and both $(\mathcal E_d,D)$ and $(\mathcal E_d,W_2)$ are complete.
\item[(iii)]
For any probability laws $P_1,\ldots,P_N$ on $\R^d$
with finite second moments, the constrained
Wasserstein problem \eqref{eq:target}
admits at least one minimizer in $\cE$.
\end{enumerate}
\end{proposition}

\begin{proof}
{
We first establish a bounded-moment closure property
that will be used in both~(i) and~(iii).}
Let
$P_n=\mathcal L({\mu_n}+\Sigma_n^{1/2}R_nU)$
have uniformly bounded second moments and
{converge weakly to $P$}.
The sequences of means ${\mu_n}$ and covariances
$\Sigma_n$ are bounded.
{The radial laws are tight since $\E R_n^2=d$.
Passing to a subsequence if necessary, we may therefore assume that}
${\mu_n\to\mu}$, $\Sigma_n\to S\succeq0$ and
$R_n\Rightarrow R$.
Independence and continuity of the matrix square root imply that the
weak limit is $\mathcal L({\mu}+S^{1/2}RU)$.
Put $a=\E R^2/d\le1$.
If $a=0$ or $S=0$, this is a point mass. Otherwise replace $R$ by
$R/\sqrt a$ and $S$ by $aS$ to obtain the required normalization.
Thus every such weak limit belongs to the class.

In particular any $W_2$ limit of members of the class belongs to it.
{
To complete~(i), fix
$P=\mathcal L(\mu+\Sigma^{1/2}RU)\in\cE$ and define
$P_\varepsilon
=\mathcal L\bigl(\mu+(\Sigma+\varepsilon I_d)^{1/2}RU\bigr),
\ \varepsilon>0.$
Then $P_\varepsilon\in\mathcal E_d^+$ and, since the radial law
is unchanged,
\[
W_2^2(P_\varepsilon,P)
\le D^2(P_\varepsilon,P)
=d_B^2(\Sigma+\varepsilon I_d,\Sigma)
\longrightarrow0
\]
by continuity of the matrix square root.
Together with closure, this proves
$\cE=\overline{\mathcal E_d^+}^{\,W_2}$.
}

{
For~(ii), the inequality $W_2\le D$ shows that only the
implication from $W_2$-convergence to $D$-convergence needs proof.
}
Suppose $P_n\to P$ in $W_2$. Then ${\mu_n\to\mu}$ and
$\Sigma_n\to\Sigma$.
If $\Sigma=0$, the defining formula gives
$D^2(P_n,P)=\|{\mu_n-\mu}\|^2+\tr\Sigma_n\to0$.
If $\Sigma\ne0$, consider an arbitrary weakly convergent subsequence
of the tight radial laws, $R_{n_j}\Rightarrow R_*$.
Its induced law is
$P=\mathcal L({\mu}+\Sigma^{1/2}R_*U)$.
Since the covariance of $P$ is $\Sigma\ne0$, the covariance identity
forces $\E R_*^2=d$.
The standardized ambient spherical radial law is identifiable:
the characteristic generator is known on all of $[0,\infty)$ by
evaluating the characteristic function along any direction of
positive variance.
Hence $R_*$ has the radial law of $P$.
All subsequential limits are therefore identical, and
$R_n\Rightarrow R_P$ with convergence of second moments.
Thus their quantiles converge in $L^2$, and the formula for $D$
proves the claim.

For completeness, part (i) and the completeness of $(\mathcal P_2(\mathbb R^d),W_2)$ show immediately that $(\mathcal E_d,W_2)$ is complete. If $(P_n)$ is $D$-Cauchy, then it is $W_2$-Cauchy because $W_2\le D$. Hence it converges in $W_2$ to some $P\in\mathcal E_d$, and the equivalence of the two notions of convergence established above yields $D(P_n,P)\to0$. Thus $(\mathcal E_d,D)$ is also complete.

{
Finally, to prove~(iii), let $(P^{(n)})\subset\cE$ be a minimizing
sequence for \eqref{eq:target}.
Its objective values are bounded and $\lambda_1>0$, so
$W_2(P^{(n)},P_1)$ is bounded.
The inequality
\[
\left(\int\|x\|^2\,P^{(n)}(dx)\right)^{1/2}
\le W_2(P^{(n)},P_1)
   +\left(\int\|x\|^2\,P_1(dx)\right)^{1/2}
\]
therefore gives uniformly bounded second moments.
}
Tightness gives a weak subsequential limit {$P_W$},
which belongs to the model by the bounded-moment closure
argument above.
Lower semicontinuity of each squared transport cost under weak
convergence proves {that $P_W$ attains the infimum
$V_W^{\mathcal E}$ in \eqref{eq:target}}.
\end{proof}

\subsection{Wasserstein decomposition and approximation bounds}

For spherical covariance-$I_d$ laws define
\[
 \mathcal W_C^2(P_0,Q_0)=\inf_{(Z,W)\in\Pi(P_0,Q_0)}
       \E (Z-W)^\top C(Z-W).
\]
This is $W_2^2(C^{1/2}_\#P_0,C^{1/2}_\#Q_0)$, including when $C$
is singular. The next result isolates exactly the transport problem left
after accounting for the means and covariances. For positive definite covariance matrices,
it is \cite[Proposition~2.3]{AnsariRuschendorf2026};
the semidefinite case follows by continuity.

\begin{theorem}
\label{thm:common-reduction}
For $P,Q\in\cE$, $W_2^2(P,Q)=G^2(P,Q)+\mathcal W_{C_{PQ}}^2(P_0,Q_0)$.
\end{theorem}

\begin{proof}
Replace $\Sigma_P,\Sigma_Q$ by
{$\Sigma_{P_\varepsilon}:=\Sigma_P+\varepsilon I_d,\Sigma_{Q_\varepsilon}:=\Sigma_Q+\varepsilon I_d$},
keeping the means and radial laws fixed.
It is easy to see that the resulting laws $P_\varepsilon,Q_\varepsilon$
converge to $P,Q$ in $W_2$. Also, since $C_{P_\varepsilon Q_\varepsilon}\to C_{PQ}$, it follows that $G(P_\varepsilon, Q_\varepsilon)\to G(P,Q)$. Now, for fixed standardized spherical marginals,
\[
 \bigl|\mathcal W_H^2(P_0,Q_0)
       -\mathcal W_K^2(P_0,Q_0)\bigr|
 \le4d\,\|H-K\|_{\op},
 \qquad H,K\succeq0,
\]
because every coupling $(Z,W)$ satisfies
$\E\|Z-W\|^2\le4d$.
Thus all terms in the positive definite decomposition
are continuous under this regularization, and passing
to the limit proves \eqref{thm:common-reduction}.
\end{proof}

The preceding subsection established
$G(P,Q)\le W_2(P,Q)\le D(P,Q)$.
The decomposition immediately improves the lower bound
by using $C\succeq\lambda_{\min}(C)I_d$, and hence
gives a sharper estimate of the approximation error.
For positive definite covariances, the following bounds
are those of \cite[Corollary~3.5]{AnsariRuschendorf2026}.

\begin{corollary}
\label{cor:elementary-error}
For $P,Q\in\cE$ and $C=C_{PQ}$,
\begin{equation}
 G^2(P,Q)+\lambda_{\min}(C)\delta_{PQ}^2
 \le W_2^2(P,Q)
 \le D^2(P,Q)
 =G^2(P,Q)+\frac{\tr C}{d}\delta_{PQ}^2.
 \label{eq:sandwich}
\end{equation}
Consequently,
\begin{equation}
 0\le D^2(P,Q)-W_2^2(P,Q)
 \le
 \left(\frac{\tr C}{d}-\lambda_{\min}(C)\right)
 \delta_{PQ}^2.
 \label{eq:anisotropy}
\end{equation}
\end{corollary}

\begin{proof}
Since $C\succeq\lambda_{\min}(C)I_d$,
\(
 \mathcal W_C^2(P_0,Q_0)
 \ge\lambda_{\min}(C)W_2^2(P_0,Q_0)
 =\lambda_{\min}(C)\delta_{PQ}^2.
\)
The lower bound follows from
Theorem~\ref{thm:common-reduction}, and the upper bound
from Lemma~\ref{lem:coupling}.
Subtracting the lower bound from $D^2(P,Q)$ gives
\eqref{eq:anisotropy}.
\end{proof}

The elementary estimate \eqref{eq:anisotropy} shows
how radial mismatch and anisotropy jointly control
the error. In particular, if $C=cI_d$ with $c\ge0$,
then $D=W_2$ for arbitrary radial laws.
For $c=0$, one has $D=W_2=G$.
For $c>0$, both covariance matrices are positive
definite and the condition is equivalent to
\begin{equation}
 \Sigma_Q=c^2\Sigma_P^{-1},\qquad c>0.
 \label{eq:inverse}
\end{equation}
This case and its optimal transport map also appear
in \cite[Corollary~3.3]{AnsariRuschendorf2026}.
Proposition~\ref{prop:optimal-map} shows that, under
the stated nonlinearity assumption, this condition
is also necessary for optimality of the particular
map \eqref{eq:map}.

\begin{remark}[Common covariance and local relative accuracy]
For $\Sigma_P=\Sigma_Q=\Sigma$, one has $C=\Sigma$ and
\(
 D^2(P,Q)=\|\mu_P-\mu_Q\|^2
          +\frac{\tr\Sigma}{d}\delta_{PQ}^2.
\)
The bound \eqref{eq:anisotropy} then depends on the
difference between the average and smallest eigenvalues
of the common covariance. More generally, if $G(P,Q)>0$,
\[
 0\le\frac{D}{W_2}-1
 =\frac{D^2-W_2^2}{W_2(D+W_2)}
 \le
 \frac{(\tr C/d-\lambda_{\min}(C))\delta_{PQ}^2}
      {2G^2(P,Q)}.
\]
For fixed means and covariances with $G(P,Q)>0$,
the relative error is therefore second order as
the standardized radial laws approach each other.
This is not a uniform assertion when $G$ also tends
to zero.
\end{remark}

\begin{remark}[Sharper approximation bounds]
For positive definite covariances, the nested-projection lower
bound of \cite[Theorem~3.6]{AnsariRuschendorf2026} can strengthen
the lower bound in \eqref{eq:sandwich} and hence sharpen the
upper bound on $D^2(P,Q)-W_2^2(P,Q)$.
Its evaluation involves additional one-dimensional Wasserstein
distances between projected radial laws.
We do not pursue this refinement here.
\end{remark}

\subsection{Optimality of the explicit map}
Return to positive definite covariances and an absolutely continuous
source. Composing radial and linear optimal transports need not give
an optimal coupling \cite[Proposition~3.14]{Cuesta1993}. We therefore
ask when the particular map \eqref{eq:map} is optimal. The inverse-covariance condition \eqref{eq:inverse} is sufficient by
Theorem~\ref{thm:common-reduction}; see also
\cite[Corollary~3.3]{AnsariRuschendorf2026}. We show that this condition
is also necessary when the radial scaling is nonconstant under the
regularity assumptions below.

\begin{proposition}\label{prop:optimal-map}
Suppose $\Sigma_P,\Sigma_Q\succ0$ and $P$ is absolutely
continuous. Let $a(r)=\tau(r)/r$. Suppose $a$ is $C^1$ on an open interval
$I\subset(0,\infty)$ contained in the support of the source radius, and
$a'$ is not identically zero there. Then \eqref{eq:map} is
optimal if and only if \eqref{eq:inverse} holds. If $q_P=q_Q$, then \eqref{eq:map} is optimal for any positive definite covariances.
\end{proposition}
\begin{proof}
 Sufficiency follows from
Theorem~\ref{thm:common-reduction}, because under \eqref{eq:inverse}
the common-direction coupling attains the Wasserstein cost.
For necessity, suppose that \eqref{eq:map} is optimal.
Center the laws and set $H=\Sigma_P^{-1}$. Since
{$\nabla r(x)=Hx/r(x)$}, the product rule yields
\[
 D\widetilde T(x)=a(r)T_B+\frac{a'(r)}r(T_Bx)(Hx)^\top.
\]

Let $\Omega=\{x:r(x)\in I\}$. Since
$I\subset\operatorname{supp}(R_P)$ and the direction is
uniform and independent of the radius,
$\Omega\subset\operatorname{supp}(P)$.
By \cite{Brenier1991}, there exists
a proper lower semicontinuous convex function $\varphi$
such that $\widetilde T=\nabla\varphi$ $P$-almost surely.
The set where this equality holds is dense in $\Omega$:
every open ball contained in $\Omega$ has positive
$P$-measure.
Since $\widetilde T$ is continuous on $\Omega$ and the
graph of $\partial\varphi$ is closed
\cite[Theorem~24.4]{Rockafellar1970}, it follows that
$\widetilde T(x)\in\partial\varphi(x)$ for every
$x\in\Omega$. The subgradient inequalities at $x$
and $x+h$ therefore give
\[
0\le
\varphi(x+h)-\varphi(x)-\langle\widetilde T(x),h\rangle
\le
\|\widetilde T(x+h)-\widetilde T(x)\|\,\|h\|
=o(\|h\|).
\]
Thus $\nabla\varphi=\widetilde T$ throughout $\Omega$.
Because $\widetilde T$ is $C^1$ there,
$\varphi$ is $C^2$ on $\Omega$, and
$D\widetilde T=D^2\varphi$ is symmetric.
Choose $r_0\in I$ such that $a'(r_0)\ne0$.
Since $T_B$ is symmetric, the Jacobian identity forces
$(T_Bx)(Hx)^\top=(Hx)(T_Bx)^\top$,
hence $T_Bx$ and$Hx$ are parallel
for every $x$ with $r(x)=r_0$. Homogeneity then
extends this relation to every $x\ne0$.
Thus every nonzero vector is an eigenvector of
$H^{-1}T_B$. Applying this to coordinate vectors and their
pairwise sums shows that the eigenvalues agree, so
$T_B=cH$ for a scalar $c>0$.
Using $T_B\Sigma_PT_B=\Sigma_Q$ proves \eqref{eq:inverse}.

Finally, if $q_P=q_Q$, then $a(R_P)=1$ almost surely, so the
centered map coincides $P$-almost surely with $x\mapsto T_Bx$,
the gradient of a convex quadratic, and therefore, it is optimal by \cite{Brenier1991}.
\end{proof}

\begin{remark}[Commutativity is not transport optimality]
In dimension one the corresponding coupling is monotone and optimal.
In dimensions $d\ge2$, simultaneous diagonalizability of the two
covariances does not suffice under the nonlinear assumptions above: the
stronger inverse relation is required. Commutativity will nevertheless make
the surrogate barycenter explicit in Section~\ref{sec:bary}.
\end{remark}

\section{A convex problem for structured barycenters}\label{sec:bary}
 We now study barycenters associated with the metric $D$. Given inputs $P_j=(\mu_j,\Sigma_j,q_j)$, $j=1,\ldots,N$, and weights $\lambda_j>0$ with
$\sum_{j=1}^N\lambda_j=1$, a $D$-barycenter is any minimizer over $\cE$ of $\F_D(P):=\sum_j\lambda_jD^2(P,P_j)$. We write $V_D=\inf_{P\in\cE}\F_D(P)$ for the optimal value.
{We also write $\F_W(P):=\sum_j\lambda_jW_2^2(P,P_j)$.}
The location minimizes separately at $\bar \mu=\sum_j\lambda_j\mu_j$.
Set
\begin{equation}
 C_0=\sum_j\lambda_j\{\|\mu_j-\bar \mu\|^2+\tr\Sigma_j\},\quad
 R_{ij}=\langle q_i,q_j\rangle/d,\quad
 \kappa_j(B)=\tr(\Sigma_j^{1/2}B\Sigma_j^{1/2})^{1/2}.
 \label{eq:ingredients}
\end{equation}
If $P_j$ is a point mass, then $\Sigma_j=0$ and
$\kappa_j(B)=0$ for every $B\succeq0$, so the choice of
$q_j$ does not affect the objective. From now on, we exclude the trivial case in which every input is a point
mass; its barycenter is simply $\delta_{\bar \mu}$.

Our formulation recovers the Bures--Wasserstein barycenter
for a common standardized radial law \cite{AguehCarlier2011,Alvarez2016}
and the radial Wasserstein barycenter for spherical inputs
\cite{GhaffariWalker2023,ChenZhang2025}.
We extend these constructions to $\mathcal E_d$, allowing
both covariance matrices and radial laws to vary.
The $D$-barycenter problem reduces to a convex matrix
optimization problem, yielding existence, conditions for
uniqueness, and explicit solutions in special cases.
We also quantify its approximation to the elliptically
constrained Wasserstein optimum.

\subsection{Reduction to a convex matrix problem}

The following result optimizes the radial quantile and
covariance scale for each fixed covariance shape, reducing the
barycenter problem to a matrix optimization problem.

\begin{theorem}\label{thm:reduction}
On $\cS=\{B\succeq0:\tr B=1\}$ define
\begin{equation}
 h_B=\sum_j\lambda_j\kappa_j(B)q_j,\qquad
 \Phi(B)=\|h_B\|_2^2/d
 =\sum_{i,j}\lambda_i\lambda_j R_{ij}\kappa_i(B)\kappa_j(B).
 \label{eq:Phi}
\end{equation}
If $B_\star$ maximizes $\Phi$,  the parameters
\begin{equation}
 \mu_\star=\bar \mu,\qquad
 \Sigma_\star=\Phi(B_\star)B_\star,\qquad
 q_\star=h_{B_\star}/\sqrt{\Phi(B_\star)},
 \label{eq:reconstruct}
\end{equation}
define a $D$-barycenter, with objective value $V_D=C_0-\Phi(B_\star)$. {Since $\Phi$ attains its maximum on $\cS$, a $D$-barycenter exists. Moreover,} 
every $D$-barycenter arises this way.
\end{theorem}
\begin{proof}  The location component separates
from the centered part of the objective and is minimized at
$\bar \mu=\sum_j\lambda_j\mu_j$. For a candidate with nonzero covariance, write uniquely
$\Sigma=s^2B$, where $s=\sqrt{\tr\Sigma}>0$ and $B\in\cS$.
Since $\kappa_j(s^2B)=s\kappa_j(B)$, the distance formula gives
\begin{equation}
 \F_D(\mu,s^2B,q)
 =C_0+\|\mu-\bar \mu\|^2+s^2-\frac{2s}{d}\langle q,h_B\rangle.
 \label{eq:conditional-objective}
\end{equation}

For fixed $s,B$ with $h_B\ne0$, minimizing over $q$ means maximizing
$\langle q,h_B\rangle$ subject to $q\in\cQ$. Cauchy--Schwarz gives
\[
 \langle q,h_B\rangle\le\sqrt d\,\|h_B\|_2,
 \qquad q_B=\sqrt d\,\frac{h_B}{\|h_B\|_2}
           =\frac{h_B}{\sqrt{\Phi(B)}}.
\]
 Moreover, $q_B\in\cQ$, since $h_B$ is a nonnegative linear
combination of nonnegative nondecreasing quantile functions and $\|q_B\|_2^2=d$.
Therefore the Cauchy--Schwarz bound is attained.
Substitution into \eqref{eq:conditional-objective} leaves
\[
 s^2-2s\sqrt{\Phi(B)}
       =(s-\sqrt{\Phi(B)})^2-\Phi(B).
\]
The optimal scale is therefore $s_B=\sqrt{\Phi(B)}$, and the minimized
objective at shape $B$ is $C_0-\Phi(B)$.

Compactness of $\cS$ and continuity ensure that
$\Phi$ attains its maximum. This maximum is positive,
since at least one input has nonzero covariance and hence
$h_{I_d/d}\ne0$. If $h_B=0$, the infimum over positive
scales is $C_0$; it is attained at zero scale by the point
mass $\delta_{\bar\mu}$. Since the global minimum is
$C_0-\max_{B\in\cS}\Phi(B)<C_0$, every barycenter has
nonzero covariance and $h_B\ne0$. The preceding
minimizations then give \eqref{eq:reconstruct} at each
maximizer of $\Phi$. Conversely, every barycenter must
attain equality in the location, quantile, and scale
minimizations, so its shape maximizes $\Phi$ and its
parameters have the stated form.
\end{proof}

 The barycenter radial quantile is therefore a normalized
positive linear combination of the input quantiles. Its coefficients depend
on the similarity term of the covariances, so the radial and covariance components are not
averaged independently. The reduced optimization depends on the radial laws
only through the finite Gram matrix $R$; the quantile functions themselves are
needed only to reconstruct the barycenter radial law.

The concavity of squared fidelity is well known; see, for example, \cite{Uhlmann2010}. We provide a new proof that also yields the equality condition needed for the uniqueness argument below.

\begin{lemma}
\label{lem:squared-affinity-concave}
For $A\succeq0$, the function
\[
 f_A(B)=\operatorname{tr}\Bigl(
 (A^{1/2}BA^{1/2})^{1/2}\Bigr)^2,\qquad B\succeq0,
\]
is concave and positively homogeneous of degree one. If $A\succ0$, its
restriction to $\mathcal S_d=\{B\succeq0:\operatorname{tr}B=1\}$ is
strictly concave.
\end{lemma}
\begin{proof}

The function $g(C)=\tr\sqrt C$ is strictly concave on
the positive semidefinite cone by
\cite[Theorem~7]{Bhatia2019}, and satisfies
$g(sC)=\sqrt{s}\,g(C)$. Thus $f_A$ is homogeneous
of degree one. Given $B_0,B_1\succeq 0$, set $C_i=A^{1/2}B_iA^{1/2}$ and $c_i=g(C_i)^2 = f_A(B_i)$.
If either $c_i=0$, concavity follows immediately from
homogeneity. Otherwise, for $t\in(0,1)$, put
$s=(1-t)c_0+tc_1$ and $\theta=tc_1/s$.
Since $g(C_i/c_i)=1$,
\[
g((1-t)C_0+tC_1)
=\sqrt{s}\,g\left((1-\theta)\frac{C_0}{c_0}
+\theta\frac{C_1}{c_1}\right)\ge\sqrt{s}.
\]
Squaring proves concavity. If $A\succ0$ and
$B_0,B_1\in\cS$ are distinct, then
$C_0/c_0\ne C_1/c_1$, since equality would force
$B_0,B_1$ to be proportional and hence equal.
Strict concavity of $g$ therefore gives strictness.
\end{proof}

\begin{samepage}
\begin{theorem}
\label{thm:convex-barycenter}
With the notation in \eqref{eq:ingredients}, the reduced objective
\[
 \Phi(B)=\sum_{i,j}\lambda_i\lambda_jR_{ij}\kappa_i(B)\kappa_j(B)
\]
is concave on the positive semidefinite cone. Consequently maximizing
$\Phi$ over $\mathcal S_d$ is a convex optimization problem.
If at least one $\Sigma_j$ is positive definite, its maximizer is unique
and positive definite, and the $D$-barycenter is unique.
\end{theorem}
\end{samepage}
\begin{proof}
By Lemma~\ref{lem:squared-affinity-concave}, $f_j=\kappa_j^2$ is
nonnegative and concave. The geometric mean $(x,y)\mapsto\sqrt{xy}$ is
concave and increasing in both variables on the nonnegative quadrant.
For $B_t=(1-t)B_0+tB_1$, apply first monotonicity to the concavity
bounds for $f_i,f_j$, then concavity of the geometric mean. This gives
\[
 \sqrt{f_i(B_t)f_j(B_t)}
 \ge(1-t)\sqrt{f_i(B_0)f_j(B_0)}
       +t\sqrt{f_i(B_1)f_j(B_1)}.
\]
Thus $\kappa_i\kappa_j=\sqrt{f_if_j}$ is concave. All coefficients
$\lambda_i\lambda_jR_{ij}$ are nonnegative, which proves concavity of
$\Phi$. If $\Sigma_{j_0}\succ0$, the diagonal summand
$\lambda_{j_0}^2R_{j_0j_0}f_{j_0}=\lambda_{j_0}^2f_{j_0}$ is strictly
concave on $\mathcal S_d$, giving uniqueness.

To rule out a singular maximizer, take singular $B\in\mathcal S_d$ and
$B_\epsilon=(1-\epsilon)B+\epsilon I_d/d$. Put
$a=\lambda_{\min}(\Sigma_{j_0})>0$ and
$k=d-\operatorname{rank}B\ge1$, and set
$C=\Sigma_{j_0}^{1/2}B\Sigma_{j_0}^{1/2}$. Since $\Sigma_{j_0}\succeq aI_d$ and $C$ has $k$
zero eigenvalues,
\[
\Sigma_{j_0}^{1/2}B_\epsilon\Sigma_{j_0}^{1/2}
\succeq (1-\epsilon)\Sigma_{j_0}^{1/2}B\Sigma_{j_0}^{1/2}+\frac{\epsilon a}{d}I_d.
\]
Applying eigenvalue monotonicity separately to the
$d-k$ positive and $k$ zero eigenvalues of {$C$}, and then
taking square roots and summing, gives
\(
\kappa_{j_0}(B_\epsilon)
\ge\sqrt{1-\epsilon}\,\kappa_{j_0}(B)
     +k\sqrt{\epsilon a/d}.
\)
For every other input,
$\kappa_j(B_\epsilon)\ge\sqrt{1-\epsilon}\kappa_j(B)$.
Keeping only the gain in the $j_0,j_0$ summand yields
\[
 \Phi(B_\epsilon)\ge(1-\epsilon)\Phi(B)
 +2\lambda_{j_0}^2\sqrt{1-\epsilon}\kappa_{j_0}(B)
   k\sqrt{\epsilon a/d}.
\]
Here $\kappa_{j_0}(B)>0$: the loss is of order $\epsilon$, whereas
the gain in the newly opened covariance directions is of order
$\sqrt\epsilon$. Therefore, $\Phi(B_\epsilon)>\Phi(B)$ for
small enough $\epsilon>0$, and we conclude that the unique {maximizer} of $\Phi$ is positive definite.
Theorem~\ref{thm:reduction} determines its scale and quantile uniquely;
the location is the weighted input mean.
\end{proof}

\begin{proposition}
\label{prop:shape-certificate}
For $B\succ0$ with $\operatorname{tr}B=1$, let
$\epsilon(B)=\lambda_{\max}(\nabla \Phi(B))-\Phi(B)$.
Then
\[
 0\le\max_{C\in\mathcal S_d}\Phi(C)-\Phi(B)\le\epsilon(B).
\]
Thus, if $P_B$ denotes the elliptical law obtained by optimizing the radial
quantile and scale at $B$, then
\(
 0\le\mathcal F_D(P_B)-V_D\le\epsilon(B).
\)
In particular, a positive definite $B$ is optimal exactly when
$\nabla \Phi(B)=\Phi(B)I_d$.
\end{proposition}
\begin{proof}
The function $\Phi$ is homogeneous of degree one, so
$\operatorname{tr}(\nabla \Phi(B)B)=\Phi(B)$ (differentiate $g(t)=\Phi(tB)$ and evaluate at $t=1$). Concavity gives, for every
$C\in\mathcal S_d$,
\[
 \Phi(C)\le\Phi(B)+\operatorname{tr}(\nabla \Phi(B)(C-B))
           =\operatorname{tr}(\nabla \Phi(B)C)\le\lambda_{\max}(\nabla \Phi(B)).
\]
Theorem~\ref{thm:reduction} gives
$\mathcal F_D(P_B)=C_0-\Phi(B)$, where
$C_0=\sum_j\lambda_j\{\|\mu_j-\bar \mu\|^2+\operatorname{tr}\Sigma_j\}$.
This proves the two error bounds. The displayed inequality proves sufficiency when $\nabla\Phi(B)=\Phi(B)I_d$. Conversely, if $B$ is optimal, then $B\succ0$ lies in the relative interior of $\mathcal S_d$.
The first-order optimality condition makes $\nabla\Phi(B)$ orthogonal to every symmetric trace-zero perturbation $H$, so
$\nabla\Phi(B)=cI_d$. Finally,
$\tr(\nabla\Phi(B)B)=\Phi(B)$ gives $c=\Phi(B)$.
\end{proof}

For numerical computation, differentiating
$\kappa_j(B)=\tr(\Sigma_j^{1/2}B\Sigma_j^{1/2})^{1/2}$ gives,  for every $B\succ0$,
\(
\nabla\kappa_j(B)=\tfrac12\Sigma_j^{1/2}
 (\Sigma_j^{1/2}B\Sigma_j^{1/2})^{\dagger/2}\Sigma_j^{1/2},
\)
where given $M\succeq 0$, we denote by  $M^{\dagger/2}$ the Moore--Penrose
inverse of $M^{1/2}$. Let $\boldsymbol\kappa(B)
=(\kappa_1(B),\ldots,\kappa_N(B))^\top$ and
$A=\operatorname{diag}(\lambda)R\operatorname{diag}(\lambda)$.
The chain rule in the quadratic form $\Phi=\boldsymbol\kappa^\top
A\boldsymbol\kappa$ gives
\[
 \nabla \Phi(B)=\sum_j(A\boldsymbol\kappa(B))_j\Sigma_j^{1/2}
       (\Sigma_j^{1/2}B\Sigma_j^{1/2})^{\dagger/2}\Sigma_j^{1/2} .
\]

Thus one can precompute the radial Gram matrix, optimize a trace-one matrix,
and recover the radial quantile by a finite weighted sum. Projected gradient
ascent and a local solution of the stationarity equation are both possible;
the error bound achieved assesses the resulting iterate independently of the update
rule. For singular inputs the range of $\Sigma_j^{1/2}B\Sigma_j^{1/2}$
is fixed while $B\succ0$, which justifies the inverse on that range.

\subsection{Explicit solutions and special cases}

In this subsection we identify settings in which the
$D$-barycenter has an explicit formula or a simpler
characterization. We first consider input covariances
that are diagonal in a common orthonormal basis; their
barycenter reduces to a principal-eigenvector problem.
We then examine common radial laws, common covariances,
and spherical inputs.

\begin{theorem}\label{thm:commuting}
Suppose $\Sigma_j=V\operatorname{diag}(\gamma_{j1}^2,\ldots,
\gamma_{jd}^2)V^\top$, with $\gamma_{jk}\ge0$, in a common
orthonormal basis. Let
 $\Gamma$ be the matrix with rows $\gamma_j^\top = (\gamma_{j1},\ldots,\gamma_{jd})$,
$\Lambda=\operatorname{diag}(\lambda_1,\ldots,\lambda_N)$, and
$M=\Gamma^\top\Lambda R\Lambda\Gamma$. A nonnegative unit principal
eigenvector $x_\star$ of $M$, with eigenvalue $\ell_1$, gives
\begin{equation}
 \Sigma_\star=\ell_1 V\operatorname{diag}(x_\star^2)V^\top,
 \qquad
 q_\star=\frac{\sum_j\lambda_j(\gamma_j^\top x_\star)q_j}
               {\sqrt{\ell_1}},
 \qquad V_D=C_0-\ell_1.
 \label{eq:commuting}
\end{equation}
If at least one input covariance is positive definite, this is the unique
global barycenter. With only singular inputs \eqref{eq:commuting} gives a barycenter, without
a general uniqueness conclusion.
\end{theorem}
\begin{proof}
Work in the common eigenbasis. For a diagonal sign matrix $E$, each
$\Sigma_j$ commutes with $E$, and orthogonal invariance of the trace gives
$\kappa_j(EBE)=\kappa_j(B)$. Averaging over all $2^d$ such matrices
removes the off-diagonal entries of $B$. Concavity of the trace square root
therefore gives
\[
\kappa_j(\operatorname{diag}B)
=\kappa_j\Big(\frac{1}{2^d}\sum_E EBE\Big)
\ge \frac{1}{2^d}\sum_E\kappa_j(EBE)
=\kappa_j(B).
\]
Every coefficient in \eqref{eq:Phi} is nonnegative, so this operation
cannot decrease $\Phi$, and therefore, a diagonal optimizer exists.
Write a trace-one diagonal candidate as $B=\operatorname{diag}(x^2)$,
where $x\ge0$ and $\|x\|=1$. The matrix square roots now act coordinatewise,
giving
\[
 \kappa_j(B)=\sum_k\gamma_{jk}x_k=\gamma_j^\top x,\qquad
 \Phi(B)=\sum_{i,j}\lambda_i\lambda_jR_{ij}
                  (\gamma_i^\top x)(\gamma_j^\top x)=x^\top Mx.
\]
The unconstrained Rayleigh maximum on the unit sphere is $\ell_1$.
Let $x$ be a unit eigenvector of $M$ corresponding
to $\ell_1$, and set
$x_\star=(|x_1|,\ldots,|x_d|)^\top$, which verifies $\|x_\star\|=1$.
Since every entry of $M$ is nonnegative
\(
{x_\star^\top Mx_\star}\ge x^\top Mx=\ell_1.
\)
Thus $x_\star$ also maximizes the Rayleigh quotient.
Substitution into
\eqref{eq:reconstruct} proves the formulas. With a positive definite input,
Theorem~\ref{thm:convex-barycenter} gives uniqueness among all shapes,
including nondiagonal ones.
\end{proof}

\begin{remark}
The qualification about singular inputs in the uniqueness
statement matters. For
$\Sigma_1=\operatorname{diag}(1,0)$,
$\Sigma_2=\operatorname{diag}(0,1)$, equal weights, and $R_{12}=r>0$,
$\Phi(B)=1/4+(r/2)\sqrt{B_{11}B_{22}}$.
Every $B_c=\left(\begin{smallmatrix}1/2&c\\c&1/2\end{smallmatrix}\right)$
with $|c|\le1/2$ maximizes it. The largest eigenvalue of $M$ is simple, and the spectral
construction in Theorem~\ref{thm:commuting} yields the
diagonal solution $B_0=I_2/2$, corresponding to $c=0$.
Nevertheless, every $B_c$ with $0<|c|\le1/2$ also
maximizes $\Phi$ and gives a distinct, nondiagonal
barycenter.
\end{remark}

As a particular case, when all input covariances coincide, the spectral
matrix has rank one, yielding the following explicit
formula.

\begin{corollary}
\label{cor:common-covariance}
If all $\Sigma_j=\Sigma_0\ne0$, put
$\bar q=\sum_j\lambda_jq_j$ and $r=\|\bar q\|_2^2/d$.
A $D$-barycenter is
\begin{equation}
 \Sigma_\star=r\Sigma_0,\qquad
 q_\star=\bar q/\sqrt r,\qquad
 \mu_\star=\bar\mu.
 \label{eq:commoncovbary}
\end{equation}
\end{corollary}
\begin{proof}
Write $\Sigma_0=V\operatorname{diag}(\gamma_1^2,\ldots,
\gamma_d^2)V^\top$, with $\gamma_k\ge0$.
Every row of $\Gamma$ equals $\gamma^\top$, so
$M=\Gamma^\top\Lambda R\Lambda\Gamma
  =r\,\gamma\gamma^\top$, and 
$r=\sum_{i,j}\lambda_i\lambda_jR_{ij}  = {\|\bar q\|_2^2}/{d} .$
Its largest eigenvalue and a corresponding nonnegative
unit eigenvector are
$\ell_1=r\|\gamma\|^2$ and $x_\star=\gamma/\|\gamma\|$.
Substitution into Theorem~\ref{thm:commuting}
gives \eqref{eq:commoncovbary}.
\end{proof}

We now recall two familiar barycenter constructions
in our notation.
If all $q_j=q_0$, the definition of $D$ shows that
a $D$-barycenter has parameters
$\mu_\star=\bar\mu$, $q_\star=q_0$, and
\[
\Sigma_\star\in\operatorname*{argmin}_{\Sigma\succeq0}
\sum_j\lambda_j d_B^2(\Sigma,\Sigma_j).
\]
This recovers the covariance optimization arising in
Gaussian Wasserstein barycenters \cite{AguehCarlier2011}.
Its extension to location--scatter families and a
fixed-point algorithm are developed in \cite{Alvarez2016}.

For spherical inputs $\Sigma_j=a_jI_d$, $a_j\ge0$,
with at least one $a_j>0$, set
$p_\star=\sum_j\lambda_j\sqrt{a_j}\,q_j$.
The radial barycenter results of
\cite{ChenZhang2025,GhaffariWalker2023} give a spherical
$W_2$-barycenter with physical radial quantile $p_\star$.
Since $D=W_2$ for pairs of spherical laws and $W_2\le D$
for arbitrary pairs, this law is also a $D$-barycenter.
Its parameters are
\[
\mu_\star=\bar\mu,\qquad
\Sigma_\star=\frac{\|p_\star\|_2^2}{d}I_d,\qquad
q_\star=\frac{\sqrt d\,p_\star}{\|p_\star\|_2}.
\]

In both cases, the $D$-barycenter described above is also
a Wasserstein barycenter among all probability laws
with finite second moment. For general elliptical
inputs, this agreement need not hold. The following
corollary transfers the pairwise bound
\eqref{eq:anisotropy} to a bound on the excess
Wasserstein objective relative to the minimum over $\cE$.

\begin{corollary}
\label{cor:barycenter-error}

Let $P_\star$ be a $D$-barycenter and let $P_W$
minimize $\F_W$ over $\cE$. Write
$C_{Wj}=C_{P_WP_j}$. Then
\begin{equation}
0\le \F_W(P_\star)-V_W^{\mathcal E}
\le \sum_j\lambda_j
\left\{\frac{\tr C_{Wj}}d
             -\lambda_{\min}(C_{Wj})\right\}
\|q_W-q_j\|_2^2.
\label{eq:oracle-surrogate}
\end{equation}
If $D(P_W,P_j)=W_2(P_W,P_j)$ for every $j$,
then $P_\star$ is also a constrained Wasserstein
barycenter.

\end{corollary}
\begin{proof}

Optimality of $P_\star$ and $W_2\le D$ give
\begin{align*}
\F_W(P_\star)-\F_W(P_W)
&\le \F_D(P_\star)-\F_W(P_W)\le \F_D(P_W)-\F_W(P_W)\\
&=\sum_j\lambda_j
  \{D^2(P_W,P_j)-W_2^2(P_W,P_j)\}.
\end{align*}
Applying \eqref{eq:anisotropy} proves
\eqref{eq:oracle-surrogate}. If every difference in
the last sum vanishes, the objective error is zero.
\end{proof}

The bound is small when the standardized radial laws
are close or the Bures matrices $C_{Wj}$ are nearly
scalar. It describes the accuracy of the surrogate,
but involves the generally unknown Wasserstein
minimizer $P_W$.
An alternative is to bound the optimal value
$V_W^{\mathcal E}$ from below. Indeed, for any
$L_W\le V_W^{\mathcal E}$ and any reconstructed law
$P_B$ with $\Phi(B)>0$,
\[
0\le \F_W(P_B)-V_W^{\mathcal E}
\le C_0-\Phi(B)-L_W.
\]
Thus a sharper lower bound directly improves the
resulting error estimate. Gelbrich's inequality gives
the readily available choice
\[
V_G=\min_{m,\Sigma\succeq0}
\sum_j\lambda_j
\{\|m-\mu_j\|^2+d_B^2(\Sigma,\Sigma_j)\}
\le V_W^{\mathcal E}.
\]
This bound uses only the input means and covariances.
To incorporate radial information, one can instead
use the improved pairwise lower bounds of
\cite{AnsariRuschendorf2026}. Minimizing their weighted
sum over $\cE$, or obtaining a lower bound for that
minimum, yields a corresponding lower bound for
$V_W^{\mathcal E}$.

\section{Statistical estimation of the barycenter}\label{sec:stats}

So far, our analysis has concerned population distributions.
In applications, we are interested in estimating these
distributions and their barycenter from samples.
We exploit the semiparametric structure of the elliptical
model: estimating each input amounts to estimating its
mean vector and covariance matrix, together with a
one-dimensional radial distribution.
The first subsection establishes consistency and rates
for these estimators and the resulting pairwise
$D$-distances. The second proves consistency and local
stability of the estimated barycenter and derives
rates for its distance to the population barycenter
and its excess objective.

\subsection{Consistency and rates for the estimated inputs}

For an i.i.d. sample $X_1,\ldots,X_n$ from a positive definite elliptical
law, use the sample mean $\widehat  \mu$, covariance with denominator $n$,
and fitted radii
\[
 \widehat\Sigma=\frac1n\sum_i(X_i-\widehat  \mu)(X_i-\widehat  \mu)^\top,
 \qquad
 \widehat R_i=\|\widehat\Sigma^{-1/2}(X_i-\widehat  \mu)\|.
\]
Let $\widehat R_{(1)}\le\cdots\le\widehat R_{(n)}$
be the ordered fitted radii, and define their empirical
quantile function by
$\widehat q(u)=\widehat R_{(\lceil nu\rceil)}, 0<u<1$,
and set
$\widehat P=(\widehat  \mu,\widehat\Sigma,\widehat q)$. The sample covariance is almost surely invertible for
all sufficiently large $n$. When it is singular, we assign $\widehat P$ any fixed law in $\cE$; this choice
does not affect the asymptotic results. Whenever $\widehat\Sigma$ is invertible, the radial normalization is exact:
\(
\|\widehat q\|_2^2
=\frac1n\sum_i\widehat R_i^2=d.
\)
For an absolutely continuous radial distribution $\nu$
with distribution function $F$ and density $f$, define
\begin{equation}
J_2(\nu)
:=\int_{\{0<F<1\}}\frac{F(r)(1-F(r))}{f(r)}\,dr,
\label{eq:J2}
\end{equation}
where the integrand is $+\infty$ whenever $f(r)=0$. The condition $J_2(\nu)<\infty$ implies, in particular, that $\nu$ has finite moments of every order. Indeed, writing $q=F^{-1}$, the Cauchy–Schwarz inequality gives, for $u\geq 1/2$,
$$q(u)-q(1/2)=\int_{1/2}^{u}\frac{1}{f(F^{-1}(t))}\,dt\le \sqrt{J_2(\nu)} \left(\log\frac{u}{1-u}\right)^{1/2}.$$
Thus $q(u)$ grows at most as $\sqrt{\log(1/(1-u))}$ as $u\uparrow 1$, and hence $q\in L^p(0,1)$ for every $p<\infty$. In particular, if $X$ has an elliptical distribution with standardized radial law $\nu$, then $\mathbb E\|X\|^p<\infty$ for every $p<\infty$. With this notation, the following theorem establishes
consistency and convergence rates for the estimated
elliptical inputs and their pairwise $D$-distances.

\begin{theorem}\label{thm:input-rate}
Let $P=(\mu,\Sigma,q)\in\cE$ have finite second moments
and $\Sigma\succ0$, and let $\nu$ denote its
standardized radial law.
Then $D(\widehat P,P)\to0$ almost surely.
If, additionally, 
$J_2(\nu)<\infty$, then
\begin{equation}
 \|\widehat \mu - \mu\|+\|\widehat\Sigma-\Sigma\|_F
       +\|\widehat q-q\|_2=O_{\mathbb P}(n^{-1/2})
 \quad \textnormal{and} \quad D(\widehat P,P)=O_{\mathbb P}(n^{-1/2}).
 \label{eq:input-rate}
\end{equation}
\end{theorem}
\begin{proof}

For consistency, the strong law of large numbers gives
$\widehat\mu\to\mu$ and $\widehat\Sigma\to\Sigma$
almost surely under finite second moments. It remains to establish convergence of the radial quantile.
We separate the ordinary empirical radial error from the error introduced by
estimating the mean and covariance. Put $A=\Sigma^{-1/2}$ and
$\widehat A=\widehat\Sigma^{-1/2}$.
Since $\widehat\Sigma\to\Sigma\succ0$ almost surely,
$\widehat\Sigma$ is eventually invertible and
$\widehat A\to A$ almost surely. Define the oracle radii and laws
\[
 R_i=\|A(X_i-\mu)\|,\qquad
 \nu_n^\circ=\frac1n\sum_i\delta_{R_i},\qquad
 \widehat\nu_n=\frac1n\sum_i\delta_{\widehat R_i}.
\]
The $R_i$ are i.i.d. with the population radial law $\nu$; the fitted
$\widehat R_i$ share estimated parameters and are dependent. Pairing them
observation by observation is nevertheless an admissible coupling. The reverse
triangle inequality gives
$ |\widehat R_i-R_i|
 \le\|\widehat A-A\|_\op\|X_i-\mu\|
       +\|\widehat A\|_\op\|\widehat \mu - \mu\|,$
Consequently, using the coupling that pairs each
$\widehat R_i$ with $R_i$, we obtain
\begin{align}
W_2^2(\widehat\nu_n,\nu_n^\circ)
&\le 2\|\widehat A-A\|_{\op}^2
       \frac1n\sum_i\|X_i-\mu\|^2
 +2\|\widehat A\|_{\op}^2
       \|\widehat\mu-\mu\|^2
 \xrightarrow{\mathrm{a.s.}}0.
\label{eq:fitted-radius-bound}
\end{align}
The oracle law
$\nu_n^\circ$ converges weakly to $\nu$ and its second moment converges
to $\E R^2=d$, so it converges in $W_2$. The triangle inequality and
the one-dimensional quantile formula yield
\[
 \|\widehat q-q\|_2=W_2(\widehat\nu_n,\nu)
 \le W_2(\widehat\nu_n,\nu_n^\circ)+W_2(\nu_n^\circ,\nu)\longrightarrow0.
\]
Continuity of \eqref{eq:D} now proves strong consistency.

For the rate, finite fourth moments imply that the mean and covariance errors are
$O_{\mathbb P}(n^{-1/2})$. The inverse square root is locally Lipschitz
around $\Sigma\succ0$, so the right side of
\eqref{eq:fitted-radius-bound} is $O_{\mathbb P}(n^{-1})$.
For the oracle term the one-dimensional empirical bound
\cite[Theorem 5.1]{BobkovLedoux2019} gives
\[
 \E W_2^2(\nu_n^\circ,\nu)\le\frac{2J_2(\nu)}{n+1}.
\]
Markov's inequality followed by the preceding triangle inequality gives
$\|\widehat q-q\|_2=O_{\mathbb P}(n^{-1/2})$. Moreover,
 $d_B(\widehat\Sigma,\Sigma)
 \le\|\widehat\Sigma^{1/2}-\Sigma^{1/2}\|_F
 =O_{\mathbb P}(n^{-1/2}),$
while $\kappa(\widehat\Sigma,\Sigma)/d$ stays bounded. Each squared
term in \eqref{eq:D} is therefore $O_{\mathbb P}(n^{-1})$, proving
the input metric rate.
\end{proof}

The radial assumption is substantive. A Weibull radius with tail
$e^{-cr^k}$ has $F(1-F)/f\sim r^{1-k}/(ck)$, so $J_2<\infty$ exactly
when $k>2$. Squared Gaussian radii have chi-squared distributions and $J_2=\infty$.
Thus Gaussian input laws are not covered by the root-$n$ statement based on
this condition. For a log-concave radial density, the alternative empirical
bound in \cite[Corollary 6.12]{BobkovLedoux2019} yields the safe rate
$O_{\mathbb P}(\sqrt{\log n/n})$ in \eqref{eq:input-rate}; the covariance
rate remains root-$n$. This covers chi-squared radii and Weibull radii with $k\ge1$.

\begin{remark}[Two-sample estimation rates]

Let $\widehat P$ and $\widehat Q$ be the fitted laws
based on samples of sizes $n$ and $m$, respectively.
If $P$ and $Q$ satisfy the rate assumptions of
Theorem~\ref{thm:input-rate}, the triangle inequality gives
$|D(\widehat P,\widehat Q)-D(P,Q)|
=O_{\mathbb P}(n^{-1/2}+m^{-1/2})$.
Consequently,
\[
\bigl|D^2(\widehat P,\widehat Q)-D^2(P,Q)\bigr|
=
\begin{cases}
O_{\mathbb P}(n^{-1}+m^{-1}), & P=Q,\\
O_{\mathbb P}(n^{-1/2}+m^{-1/2}), & P\ne Q.
\end{cases}
\]
The first bound follows by squaring the preceding
estimate. The second follows from
$|a^2-b^2|=|a-b|(a+b)$ and consistency.
\end{remark}

\begin{remark}[Singular covariances]
The positive definiteness assumption allows us to
recover the ambient radial variable by whitening.
If $\Sigma$ has rank $0<r<d$, then
\[
\|\Sigma^{\dagger/2}(X-\mu)\|
=R\|\Pi_\Sigma U\|,
\qquad
\|\Pi_\Sigma U\|^2
\sim\operatorname{Beta}\bigl(r/2,(d-r)/2\bigr),
\]
where $\Pi_\Sigma$ is the orthogonal projection onto
the range of $\Sigma$, and the projection factor is
independent of $R$.
Thus pseudoinverse radii contain an additional random
factor and do not directly recover the radial law
$\mathcal L(R)$ used in our fixed-dimensional model.
Although this law remains identifiable, its recovery
requires a separate estimation argument, which we
do not pursue here.
\end{remark}

\subsection{Consistency, stability, and rates for the barycenter}

In this part, we study consistency, stability,
and convergence rates for the estimated barycenter.
Consistency follows from the convergence of the
estimated inputs through a standard compactness
and continuity argument. To obtain rates, we need
additional control of the optimizer under perturbations
of the inputs. A local curvature estimate provides
this control, yielding rates for the estimated
barycenter and its excess population objective.

\begin{proposition}
\label{prop:bary-consistency}
For $j=1,\ldots,N$, let $\widehat P_j$ be the fitted law
constructed above from an i.i.d. sample of size $n_j$
from $P_j=(\mu_j,\Sigma_j,q_j)\in\cE$,
with $\Sigma_j\succ0$.
Let $P_\star$ be the unique $D$-barycenter of the
population inputs and let $\widehat P_\star$ be
a $D$-barycenter of the fitted inputs, with the same
fixed positive weights.
For fixed $N$, as $\min_j n_j\to\infty$,
\[
D(\widehat P_\star,P_\star)\longrightarrow0
\qquad\text{almost surely}.
\]
\end{proposition}

\begin{proof}
By Theorem~\ref{thm:input-rate}, the estimated means,
covariances, and radial quantiles converge almost surely
in their respective norms.
Work on the probability-one event where these
convergences hold for every $j$.
Cauchy--Schwarz gives convergence of the radial Gram
matrix $\widehat R$ to $R$.
The mapping
\[
(\Sigma,B)\longmapsto
\tr(\Sigma^{1/2}B\Sigma^{1/2})^{1/2}
\]
is continuous and therefore uniformly continuous on
every compact set $K\times\cS$.
Since $N$ is fixed and $\widehat\Sigma_j\to\Sigma_j$
for every $j$, we can choose a compact neighborhood
$K$ of the population covariances that also contains
all the estimated covariances for sufficiently large
sample sizes.
Consequently, the empirical reduced objective satisfies
\[
\sup_{B\in\cS}|\widehat\Phi(B)-\Phi(B)|\longrightarrow0.
\]
Let $\widehat B$ maximize $\widehat\Phi$.
By compactness, every subsequence of $\widehat B$
has a further subsequence converging to some $B_0$.
Passing to the limit in
$\widehat\Phi(\widehat B)\ge\widehat\Phi(B)$
for every $B\in\cS$ shows that $B_0$ maximizes $\Phi$.
Theorem~\ref{thm:convex-barycenter} gives a unique
maximizer $B_\star$, so $\widehat B\to B_\star$.

Since $\Phi(B_\star)>0$, the reconstruction formulas
in Theorem~\ref{thm:reduction} are continuous at the
limiting inputs and shape, including the radial
quantile in $L^2$.
Thus the reconstructed parameters converge, and
\eqref{eq:D} yields
$D(\widehat P_\star,P_\star)\to0$.
\end{proof}

Consistency uses compactness and continuity. A rate for the optimizer
requires more: strict concavity must be strengthened to nondegenerate local
curvature. The next lemma identifies its only null direction, overall scale,
which disappears under the trace constraint.

To make this precise, we first recall the Euclidean
matrix geometry and derivative notation used below. We work in the Euclidean space of real symmetric
matrices, equipped with the Frobenius inner product
$\langle H,K\rangle_F=\operatorname{tr}(H^\top K)$.
The positive definite matrices form an open convex
cone, whose closure is the cone of positive semidefinite
matrices.
The trace-one set $\cS$ is compact and convex.
At any positive definite $B\in\cS$, the tangent space
to the trace-one constraint is
$\{H=H^\top: \operatorname{tr}H=0\}$,
since these are precisely the directions for which
$B+tH$ remains trace one and positive definite for
all sufficiently small $|t|$.
All derivatives are taken with respect to this
Euclidean structure; $\nabla g(C)[E]$ and
$\nabla^2g(C)[E,E]$ denote the first and second
directional derivatives along $E$.

\begin{lemma}
\label{lem:barycenter-curvature}
For $C\succ0$, define $f(C)=(\operatorname{tr}\sqrt C)^2$.
Write $C=V\operatorname{diag}(p_1^2,\ldots,p_d^2)V^\top$,
where $V$ is orthogonal and $p_i>0$.
For a symmetric matrix $E$ such that
$E=V\widetilde E V^\top$,
\begin{equation}
\nabla^2 f(C)[E,E]
=\frac12\Big(\sum_i\frac{\widetilde E_{ii}}{p_i}\Big)^2
-\Big(\sum_i p_i\Big)
 \sum_{i,j}\frac{\widetilde E_{ij}^2}{p_ip_j(p_i+p_j)}.
\label{eq:affinity-hessian}
\end{equation}
It is nonpositive, with equality exactly when $E=cC$
for some scalar $c$. Consequently, for every $A\succ0$,
the Hessian of $f_A(B)=f(A^{1/2}BA^{1/2})$ is negative
definite on $\{H=H^\top:\operatorname{tr}H=0\}$ at every
$B\succ0$ with $\operatorname{tr}B=1$.
\end{lemma}

\begin{proof}

Applying the spectral Hessian formula of
\cite[Theorem~3.3]{LewisSendov2001} to the symmetric
function $h(x)=(\sum_i\sqrt{x_i})^2$,
with $f=h\circ\lambda$, where $\lambda(C)$ denotes
the vector of eigenvalues of $C$, gives
\eqref{eq:affinity-hessian}.
Cauchy--Schwarz gives
\[
\Big(\sum_i\frac{\widetilde E_{ii}}{p_i}\Big)^2
\le
\Big(\sum_i p_i\Big)
\sum_i\frac{\widetilde E_{ii}^2}{p_i^3}.
\]
After multiplication by $1/2$, this upper bound cancels
the diagonal contribution of the second sum in
\eqref{eq:affinity-hessian}; every off-diagonal
contribution is nonpositive.
Equality holds exactly when all off-diagonal entries
of $\widetilde E$ vanish and
$\widetilde E_{ii}=cp_i^2$, that is, $E=cC$.
For the second part, substitute $C=A^{1/2}BA^{1/2}$ and
$E=A^{1/2}HA^{1/2}$.
Since $A$ is invertible, $E=cC$ is equivalent to $H=cB$.
The trace constraint then forces $c=0$.
\end{proof}

Lemma~\ref{lem:barycenter-curvature} provides the
curvature estimate needed to strengthen consistency
to local stability.
The following theorem shows that perturbing the inputs
changes their $D$-barycenter by at most a constant times
the perturbation size, while the excess objective,
evaluated against the original inputs, is bounded
by its square.
These deterministic bounds will then yield statistical
rates for the estimated barycenter.

\begin{samepage}
\begin{theorem}
\label{thm:barycenter-stability}
Assume $\Sigma_j\succ0$ for every $j$, and let
$P_\star$ be the unique $D$-barycenter of the inputs.
There exist a neighborhood of these inputs and a finite constant $C$ such
that, for any inputs $\widetilde P_j$ in that neighborhood,
if we denote their $D$-barycenter by $\widetilde P_\star$, setting
\(
 \delta=\sum_j
 \bigl(\|\widetilde \mu_j-\mu_j\|
 +\|\widetilde\Sigma_j-\Sigma_j\|_F
 +\|\widetilde q_j-q_j\|_{L^2}\bigr)
\)
gives
\begin{gather}
D(\widetilde P_\star,P_\star)\le C\delta,
\label{eq:bary-stability}\\
0\le\mathcal F_D(\widetilde P_\star)-\mathcal F_D(P_\star)
\le C\delta^2.
\label{eq:bary-regret}
\end{gather}
The shape $B_\star$ and scale $s_\star$ are locally smooth functions of
the finite parameters $(\Sigma_1,\ldots,\Sigma_N,R)$, with
$R_{ij}=d^{-1}\langle q_i,q_j\rangle$.
Thus, after changing $C$, the bounds hold with
\(
 \delta=\big(\sum_j\lambda_jD^2(\widetilde P_j,P_j)\big)^{1/2}.
\)
\end{theorem}
\end{samepage}

\begin{proof}

Throughout the proof, $C>0$ denotes a constant
depending only on the fixed inputs and weights,
whose value may change from line to line.
We recall the notation from the proof of
Theorem~\ref{thm:reduction}: $h_B=\sum_j\lambda_j\kappa_j(B)q_j$,
$\Phi(B)=d^{-1}\|h_B\|_2^2$,
$q_B=h_B/\sqrt{\Phi(B)}$, and $s_B=\sqrt{\Phi(B)}$.
The unique maximizer $B_\star$ is positive definite by Theorem~\ref{thm:convex-barycenter}.
Let {$\Pi_0H=H-\frac{\operatorname{tr}H}{d}I_d$} denote the orthogonal projection onto the
trace-zero tangent space.
Since $B_\star\succ0$, every symmetric trace-zero
direction is locally feasible. At a local maximum,
the directional derivative must vanish along all
these directions, so the first-order optimality
condition is
\(
\Pi_0\nabla\Phi(B_\star)=0.
\)
We write
\[
\Phi(B)=\sum_{i,j}\lambda_i\lambda_jR_{ij}
\sqrt{f_{\Sigma_i}(B)f_{\Sigma_j}(B)}.
\]
All summands are concave, and
Lemma~\ref{lem:barycenter-curvature} ensures that
at least one summand with $i=j$ has a negative
definite Hessian on the trace-zero tangent space.
 Therefore, at $B_\star$, the Hessian of $\Phi$
restricted to the trace-zero tangent space is
negative definite and hence invertible.

All matrix operations are smooth in $B\succ0$ and $\Sigma_j\succ0$.
The implicit-function theorem therefore gives a locally smooth
stationary solution $B_\star$ as a function of
$(\Sigma_1,\ldots,\Sigma_N,R)$, hence a local Lipschitz bound, i.e., for nearby inputs $(\widetilde\Sigma_1,\ldots,\widetilde\Sigma_N,\widetilde R)$, the unique global maximizer $\widetilde B_\star$ satisfies
\[
\|\widetilde B_\star-B_\star\|_F
\le C\Big(
\sum_j\|\widetilde\Sigma_j-\Sigma_j\|_F
+\|\widetilde R-R\|_F
\Big).
\]
By the triangle inequality, Cauchy--Schwarz, and
the normalization
$\|q_j\|_2=\|\widetilde q_j\|_2=\sqrt d$,
the Gram perturbation satisfies
\[
 |\widetilde R_{ij}-R_{ij}|
 \le d^{-1/2}\bigl(\|\widetilde q_i-q_i\|_2+
                         \|\widetilde q_j-q_j\|_2\bigr) .
\]
Consequently $\|\widetilde B_\star-B_\star\|_F\le C\delta$.

Let $\widetilde h_B$ and $\widetilde\Phi$ denote the
quantities formed from the perturbed inputs.
Each coefficient $\kappa_j(B)$ depends smoothly on
$(B,\Sigma_j)$, so the map defining $h_B$ is locally
Lipschitz jointly in the shape, the input covariances,
and the input quantiles, using the $L^2$ norm for
the latter.
Combining this dependence with the bound for
$\widetilde B_\star-B_\star$ shows that
$\widetilde h_{\widetilde B_\star}$ differs from
$h_{B_\star}$ by at most $C\delta$ in $L^2$.
Since $\Phi(B)=d^{-1}\|h_B\|_2^2$, the same local
bound holds for
$|\widetilde\Phi(\widetilde B_\star)-\Phi(B_\star)|$.
Since $\Phi(B_\star)>0$, taking square roots gives
the same bound for the scales
$s_\star=\sqrt{\Phi(B_\star)}$ and
$\widetilde s_\star=
\sqrt{\widetilde\Phi(\widetilde B_\star)}$,
which remain bounded away from zero.
The reconstruction formulas
\[
\begin{aligned}
q_\star=\frac{h_{B_\star}}{s_\star}, \qquad
\widetilde q_\star
=\frac{\widetilde h_{\widetilde B_\star}}
       {\widetilde s_\star},\qquad
\Sigma_\star=s_\star^2B_\star, \qquad
\widetilde\Sigma_\star
=\widetilde s_\star^2\widetilde B_\star
\end{aligned}
\]
therefore yield local Lipschitz bounds for the radial
quantile and covariance.
The means average linearly, so altogether,
\[
\|\widetilde\mu_\star-\mu_\star\|
+\|\widetilde\Sigma_\star-\Sigma_\star\|_F
+\|\widetilde q_\star-q_\star\|_2
\le C\delta.
\]
Finally, Lemma \ref{lem:procrustes} gives
\begin{align*}
D^2(\widetilde P_\star,P_\star)
\le \|\widetilde\mu_\star-\mu_\star\|^2
+\frac1d\int_0^1
\bigl\|
\widetilde q_\star(u)\widetilde\Sigma_\star^{1/2}
-q_\star(u)\Sigma_\star^{1/2}
\bigr\|_F^2\,du.
\end{align*}
Since $\Sigma_\star\succ0$, the matrix square root
is locally Lipschitz. Together with
$\|q_\star\|_2=\|\widetilde q_\star\|_2=\sqrt d$,
the preceding parameter bounds show that the
right-hand side is at most $C\delta^2$.
Taking square roots proves \eqref{eq:bary-stability}.

The metric bound is first order in the input perturbation. For the objective,
the optimality conditions cancel the first-order term; the following exact
identity makes that cancellation explicit. Write any candidate as
$P=(\mu,s^2B,q)$, with $\|q\|_2^2=d$. Using $h_B=s_Bq_B$,
$\langle q,q_B\rangle=d-\|q-q_B\|_2^2/2$,
and $\mathcal F_D(P_\star)=C_0-\Phi(B_\star)$,
completion of squares gives
\begin{align}
 \mathcal F_D(P)-\mathcal F_D(P_\star)
 =\|\mu-\mu_\star\|^2+(s-s_B)^2
       +\Phi(B_\star)-\Phi(B) + \frac{s\,s_B}{d}\|q-q_B\|_2^2.
 \label{eq:exact-bary-regret}
\end{align}

We apply \eqref{eq:exact-bary-regret} to
$P=\widetilde P_\star$, setting
$(\mu,s^2B,q)=
(\widetilde\mu_\star,\widetilde s_\star^2
 \widetilde B_\star,\widetilde q_\star)$.
In \eqref{eq:exact-bary-regret}, the functions
$\Phi$, $s_B$, and $q_B$ retain their definitions
from the original inputs, while the candidate
parameters are those of the perturbed barycenter.
The mean term is $O(\delta^2)$ by the preceding
parameter bound.
At the fixed shape $\widetilde B_\star$,
the parameters $\widetilde s_\star,\widetilde q_\star$
are the conditional optimizers for the perturbed
inputs, whereas
$s_{\widetilde B_\star},q_{\widetilde B_\star}$
are those for the original inputs.
The local Lipschitz dependence of these updates on
the inputs, uniformly for shapes near $B_\star$, gives
\[
|\widetilde s_\star-s_{\widetilde B_\star}|
+\|\widetilde q_\star-q_{\widetilde B_\star}\|_2
\le C\delta.
\]
Thus the squared scale error is $O(\delta^2)$.
The radial term has the same order, since its
coefficient
$\widetilde s_\star s_{\widetilde B_\star}/d$
remains bounded.
It remains to control the shape term.
Both shapes have trace one, so
$\widetilde B_\star-B_\star$ is a tangent direction.
Stationarity therefore gives
$\langle\nabla\Phi(B_\star),
       \widetilde B_\star-B_\star\rangle_F=0.$
The Hessian of $\Phi$ is bounded in a neighborhood
of $B_\star$. Taylor's theorem and maximality of
$B_\star$ consequently yield
\[
0\le\Phi(B_\star)-\Phi(\widetilde B_\star)
\le C\|\widetilde B_\star-B_\star\|_F^2
\le C\delta^2.
\]
Every term in \eqref{eq:exact-bary-regret} is therefore
$O(\delta^2)$, proving \eqref{eq:bary-regret}.

For the metric formulation, Bures and Frobenius
covariance distances are locally equivalent on
the positive definite cone. The Bures distance is induced by a smooth Riemannian
metric \cite[Theorem~5]{Bhatia2019}, and the result follows by local equivalence of smooth
Riemannian metrics in finite dimensions.
Since $\kappa(\Sigma,\widetilde\Sigma)/d$
is locally bounded above and away from zero,
\eqref{eq:D} gives
\[
D^2(P,Q)\asymp
\|\mu_P-\mu_Q\|^2
+\|\Sigma_P-\Sigma_Q\|_F^2
+\|q_P-q_Q\|_2^2 ,
\]
which proves the last assertion.
\end{proof}

We now apply the deterministic stability bounds of Theorem~\ref{thm:barycenter-stability} to
estimated inputs. The following corollary shows that
the barycenter inherits the root-$n$ input rate in $D$,
while its excess population objective is of order
$n^{-1}$.

\begin{corollary}
\label{cor:barycenter-rate}

Assume each $P_j$ has covariance $\Sigma_j\succ 0$ and an absolutely continuous
standardized radial law $\nu_j$ satisfying
$J_2(\nu_j)<\infty$.
Let $\widehat P_j$ be the fitted law constructed above
from an i.i.d. sample of size $n_j$ from $P_j$,
and let $\widehat P_\star$ be their $D$-barycenter
with the same fixed positive weights.
For fixed $N$ and $n=\min_j n_j\to\infty$,
\[
D(\widehat P_\star,P_\star)
=O_{\mathbb P}(n^{-1/2}),
\qquad
\mathcal F_D(\widehat P_\star)-V_D
=O_{\mathbb P}(n^{-1}).
\]
\end{corollary}
\begin{proof}
Theorem~\ref{thm:input-rate} gives
$\delta=O_{\mathbb P}(n^{-1/2})$.
The estimators therefore lie in the stability
neighborhood with probability tending to one.
Applying Theorem~\ref{thm:barycenter-stability}
yields both rates.
\end{proof}

\section{Exact examples and numerical experiments}\label{sec:experiments}
In this section, we illustrate the theoretical results through
examples and numerical experiments. We first compare Wasserstein
and $D$-barycenters in an example where both can be computed
explicitly. We then study the convergence of the gradient ascent algorithm and the sampling variability of the estimated
$D$-barycenter.

\subsection{An exact nonelliptical Wasserstein midpoint}
{The following construction provides an exact counterpart to the
numerical examples of Chen and Zhang \cite[Section~5]{ChenZhang2025},
showing that a Wasserstein barycenter of two elliptical distributions
need not be elliptical.}
Let $P_1$ and $P_2$ be centred elliptical distributions with
radial quantiles and covariance matrices
\begin{equation}
 q_1(w)=\sqrt{10}\,w^2,\qquad q_2(w)=2w^{1/2},
 \qquad
 \Sigma_1=\operatorname{diag}(1,4),\qquad
 \Sigma_2=\operatorname{diag}(4,1).
 \label{eq:example}
\end{equation}
Both radial quantiles have squared norm $2$.
Since $\Sigma_2=4\Sigma_1^{-1}$,
Proposition~\ref{prop:optimal-map} guarantees that the
radial--Bures map $\widetilde T$ defined in \eqref{eq:map}
is optimal.

The Wasserstein space $(\mathcal P_2(\mathbb R^2),W_2)$ is
a geodesic space: any two distributions can be joined by a
constant-speed shortest path. Since $P_1$ is absolutely
continuous, this path is unique and is obtained by moving
each point along the segment joining $x$ to $T(x)$
\cite[Theorem~7.2.2]{AmbrosioGigliSavare2008}:
\begin{equation}
 P_t=\bigl((1-t)\operatorname{id}+t\widetilde T\bigr)_{\#}P_1,
 \qquad t\in[0,1].
 \label{eq:exact-geodesic}
\end{equation}
For each $t\in(0,1)$, $P_t$ is also the unique Wasserstein
barycenter of $P_1$ and $P_2$ with weights $(1-t,t)$
\cite[Section~6.2]{AguehCarlier2011}.

\begin{proposition}\label{prop:nonclosure}
For every $t\in(0,1)$, the Wasserstein barycenter $P_t$
defined in \eqref{eq:exact-geodesic} is nonelliptical.
\end{proposition}

\begin{proof}
Let $W\sim\operatorname{Unif}(0,1)$ and
$U\sim\operatorname{Unif}(\mathbb S^1)$ be independent.
The explicit radial--Bures map yields
$P_t=\mathcal L(aU_1,bU_2)$, where
\[
 a=(1-t)q_1(W)+2tq_2(W),\qquad
 b=2(1-t)q_1(W)+tq_2(W) ,
\]
which are positive and bounded. If $P_t$ were
elliptical, its covariance-standardized version
$Z=(\sqrt{2A}\,U_1,\sqrt{2B}\,U_2)$,
where $A={a^2}/{\E a^2}$ and $B={b^2}/{\E b^2}$,
would be spherical. By rotational invariance,
$Z_1\stackrel{d}{=}Z_2$ and
$Z_1\stackrel{d}{=}(Z_1+Z_2)/\sqrt{2}$.
Expanding the fourth power and using symmetry
gives $\E Z_1^4=\E Z_2^4=3\E(Z_1^2Z_2^2)$.
Independence and the identities
$\E U_i^4=3/8$, $\E(U_1^2U_2^2)=1/8$ then give
\(
 \E A^2=\E B^2=\E AB,
\)
and therefore $\E(A-B)^2=0$. Thus $a/b$ would be almost surely constant, which is impossible
for $0<t<1$, since
$q_1(W)/q_2(W)=(\sqrt{10}/2)W^{3/2}$ is nonconstant.
\end{proof}

For equal weights, the unrestricted Wasserstein optimum is
\(
V_W^{\rm all}
=\frac14W_2^2(P_1,P_2)
=\frac14D^2(P_1,P_2),
\)
where the last equality follows from optimality of the
radial--Bures coupling in this example.
The unique unrestricted midpoint is nonelliptical by
Proposition~\ref{prop:nonclosure}. Since the elliptically
constrained minimum is attained, we therefore have
\[
V_W^{\rm all}<V_W^{\mathcal E}
\le \F_W(P_\star)\le V_D,
\]
where the last inequality follows from $W_2\le D$ and
the definition of the $D$-barycenter $P_\star$.

Since the input covariances commute,
Theorem~\ref{thm:commuting} gives an exact expression for
the $D$-barycenter $P_\star$ and its objective value
$V_D=C_0-\lambda_{\max}(M)$.
For equal weights, $C_0=5$ and
$\tr M=5/2+2\rho_{12}$, so
$C_0-\tr M=V_W^{\rm all}$.
Consequently,
\begin{equation}
0\le \F_W(P_\star)-V_W^{\mathcal E}
\le V_D-V_W^{\rm all}
=\tr M-\lambda_{\max}(M)
=\lambda_{\min}(M).
\label{eq:spectral-residual}
\end{equation}
Thus the spectral formula both determines the $D$-barycenter
exactly and bounds its excess constrained Wasserstein
objective, without requiring computation of the
constrained Wasserstein optimum. For \eqref{eq:example}, $V_D=0.717107$ and
$V_W^{\rm all}=0.692984$.
The excess constrained Wasserstein objective is therefore
at most $0.024123$.

\begin{figure}[t]
\centering
\includegraphics[width=\linewidth]{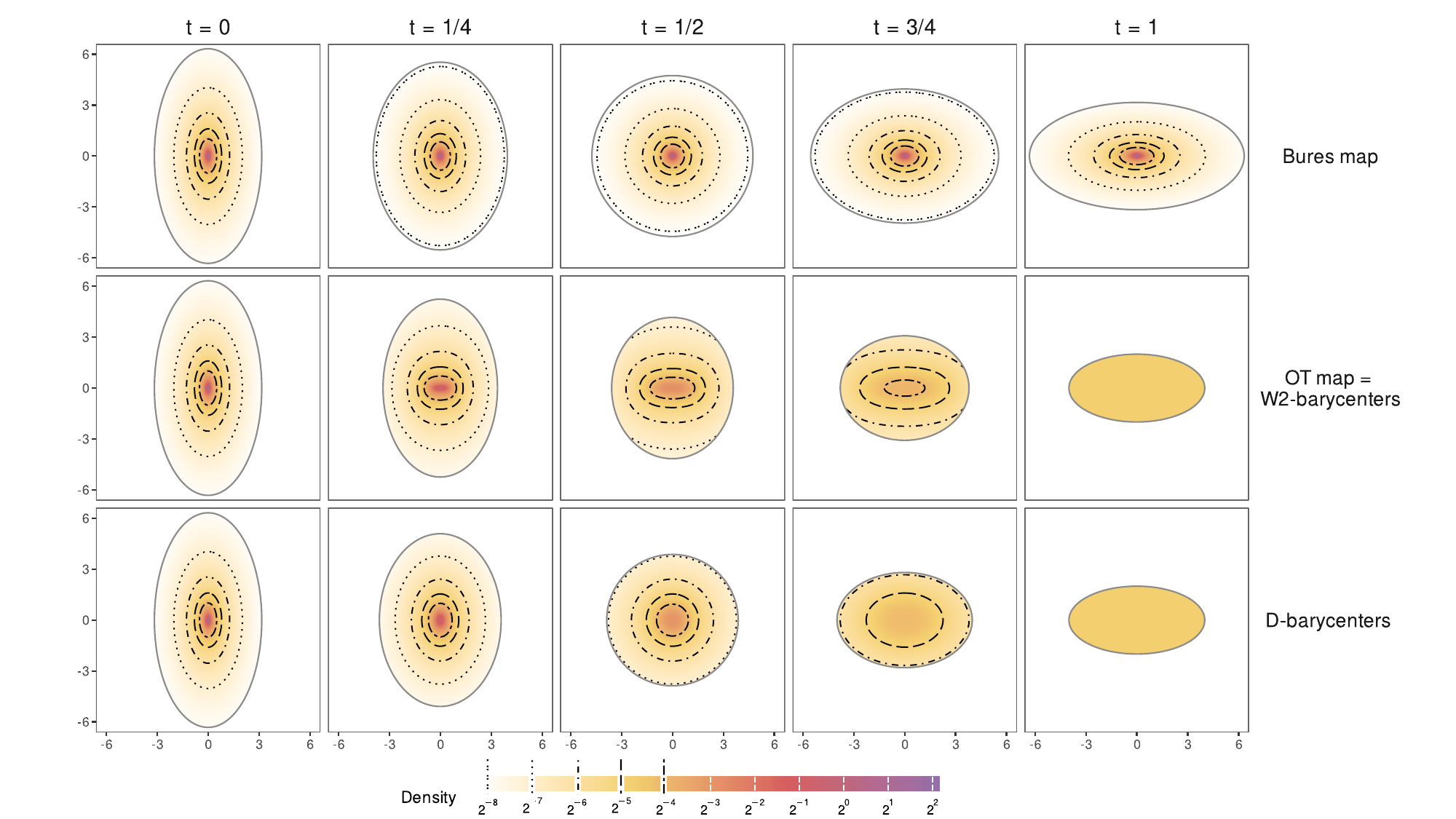}
\caption{{Three constructions for a peaked elliptical input
and a uniform elliptical target.
\emph{First row:} interpolation via the covariance Bures map,
which at $t=1$ matches the target covariance but retains the
input radial law.
\emph{Second row:} interpolation via the optimal transport map,
giving the weighted Wasserstein barycenters. This path reaches
the target, but every interior law is nonelliptical
(Proposition~\ref{prop:nonclosure}).
\emph{Third row:} weighted $D$-barycenters, which remain elliptical
and recover the target at $t=1$.
Barycenter weights are $(1-t,t)$.
Colours represent densities, black line styles identify the
density levels indicated in the legend, and grey outlines
delimit the supports.}} \label{fig:interpolation}
\end{figure}

Figure~\ref{fig:interpolation} compares these constructions
at different values of $t$. As a deliberately naive baseline,
we also show the interpolation obtained by replacing the
optimal transport map with the linear covariance Bures map.
This comparison illustrates the effect of ignoring differences
between the radial quantiles: at $t=1$, the Bures map matches
the target covariance but preserves the input radial law,
retaining its peak instead of recovering the uniform target.
In contrast, both the Wasserstein and $D$-barycenters recover
the target. The former are nonelliptical at every interior
time, whereas the latter remain elliptical.

\subsection{Numerical optimization and statistical estimation}
\label{subsec:optimization-experiment}

The convex structure established in
Theorem~\ref{thm:convex-barycenter} makes projected gradient ascent
a natural approach to maximizing $\Phi$. Starting from $B_0=I_d/d$,
we update
\[
 B_{k+1}=\Pi_{\mathcal S_\eta}
 \bigl(B_k+\xi\nabla\Phi(B_k)\bigr),\qquad
 \mathcal S_\eta=\{B\succeq\eta I_d:\operatorname{tr}B=1\},
\]
with a small $\eta>0$.  Here $\Pi_{\mathcal S_\eta}$ denotes
projection in the Frobenius norm: it preserves the eigenvectors
and replaces each eigenvalue $a_i$ by $\max\{a_i-\tau,\eta\}$,
where $\tau$ is chosen so that the resulting eigenvalues sum to one.

To evaluate convergence against a known solution, we consider $N=8$
centered, equally weighted elliptical distributions whose covariance
matrices share a common eigenvector basis,
in dimensions $d\in\{2,4,8,16\}$. For each dimension we construct the trace $d$ matrices
\[
 \Sigma_j=\tfrac{d}{\sum_{r=1}^d\ell_{jr}}\,
 \operatorname{diag}(\ell_{j1},\ldots,\ell_{jd}),
 \qquad j=1,\ldots,N,
\]
where the $\ell_{jr}$ are independent and uniform on $[1,10]$.
The common eigenvector basis allows us to apply
Theorem~\ref{thm:commuting} to compute $B_\star$.
Using \eqref{eq:reconstruct}, we then recover the remaining
parameters characterizing $P_\star$ and the optimal value $V_D$.
For the radial distributions, we consider 
\[
 q_j(u)=\sqrt{d(2a_j+1)}\,u^{a_j},\qquad j=1,\ldots,N,
\]
with $a_1,\ldots,a_N$ equally spaced in $[1/2,4]$.
The normalizing factor ensures $\int_0^1q_j(u)^2\,du=d$.
The corresponding radial laws satisfy
$J_2(\nu_j)=da_j/2<\infty$, and their normalized radial
Gram matrix is given by
\begin{equation}
 R_{ij}=\frac{\sqrt{(2a_i+1)(2a_j+1)}}{a_i+a_j+1}.
 \label{eq:powergram}
\end{equation}
\begin{figure}[t]
\centering
\includegraphics[width=.5\linewidth]
{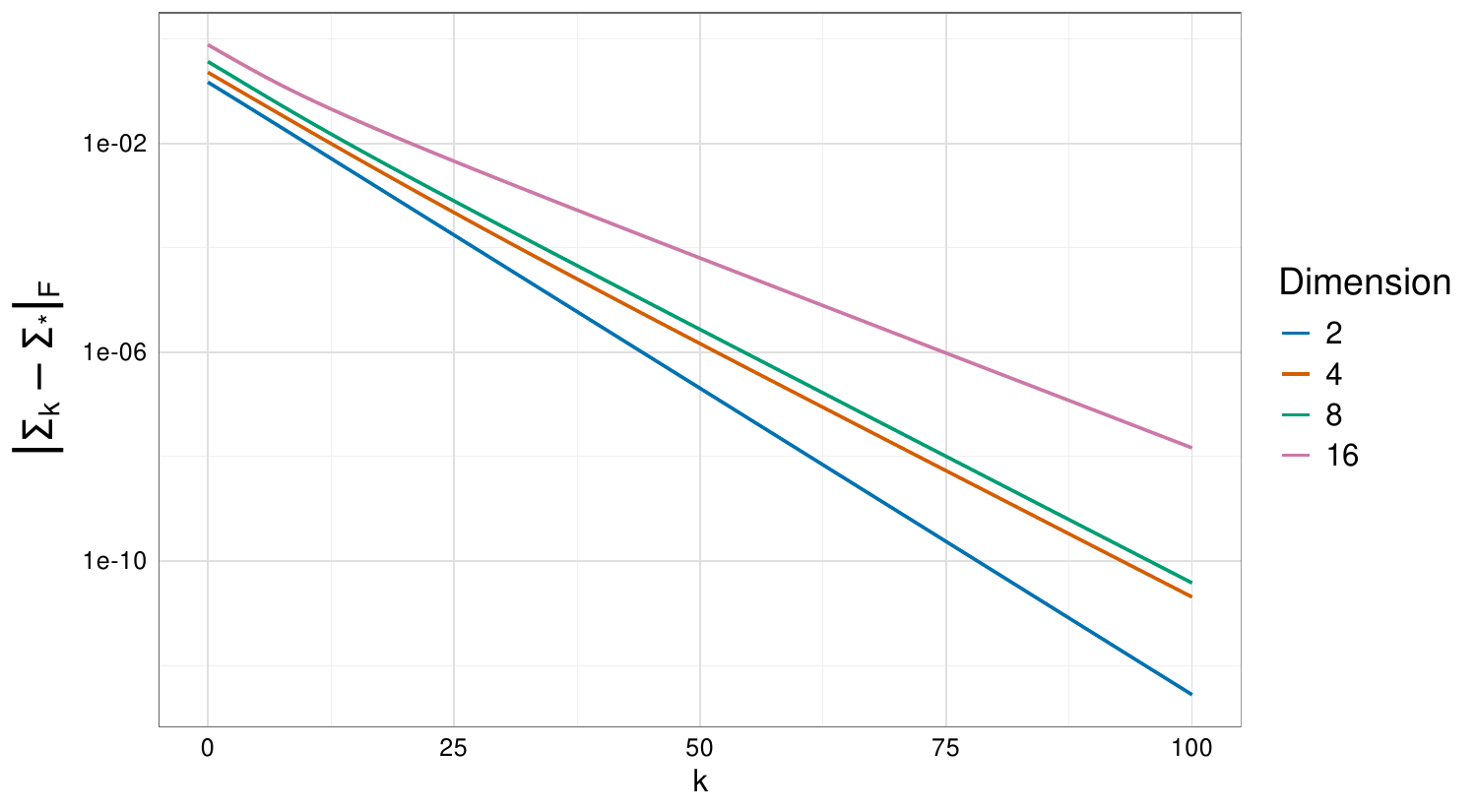}
\caption{Population convergence of projected gradient ascent.
The curves show $\|\Sigma_k-\Sigma_\star\|_F$, where
$\Sigma_\star$ is obtained from the spectral formula and
$\Sigma_k=\Phi(B_k)B_k$.}
\label{fig:solver}
\end{figure}
Using the exact population covariance $\Sigma_\star$,
Figure~\ref{fig:solver} shows the error
$\|\Sigma_k-\Sigma_\star\|_F$, where
$\Sigma_k=\Phi(B_k)B_k$, over $100$ projected gradient updates
with fixed step size $\xi=1/(2d^2)$ and $\eta=10^{-10}$.
The observed decay is slower in higher dimensions
under the chosen step-size rule. A detailed study of how convergence depends on the step size
and the spectra of the input covariance matrices is beyond
the scope of this work.

We next study sampling variability for the same population inputs.
In each replicate, we generate $2500$ independent observations per
input and use the first $n$ observations for each
$n\in\{100,300,\ldots,2500\}$, giving nested samples.
For each $n$, we estimate the means, covariances, and standardized
radial quantiles, and compute the fitted $D$-barycenter
$\widehat P_\star$ by projected gradient ascent. The covariance estimates are unrestricted and generally
do not share a common eigenbasis. We use the same initialization, step size, and $\eta$ as in the
population experiment, stopping after $10^4$ iterations or earlier if
\[
 \widehat\epsilon(B_k)
 :=\lambda_{\max}\bigl(\nabla\widehat\Phi(B_k)\bigr)
   -\widehat\Phi(B_k)
 \le 10^{-9}\max\{1,|\widehat\Phi(B_k)|\},
\]
where $\widehat\Phi$ is the reduced objective formed from the
fitted inputs. By Proposition~\ref{prop:shape-certificate},
$\widehat\epsilon(B_k)$ bounds the remaining fitted objective error.
The implementation allows at most $10^4$ updates and raises an
error if the tolerance is not reached.

\begin{figure}[t]
\centering
\includegraphics[width=\linewidth]
{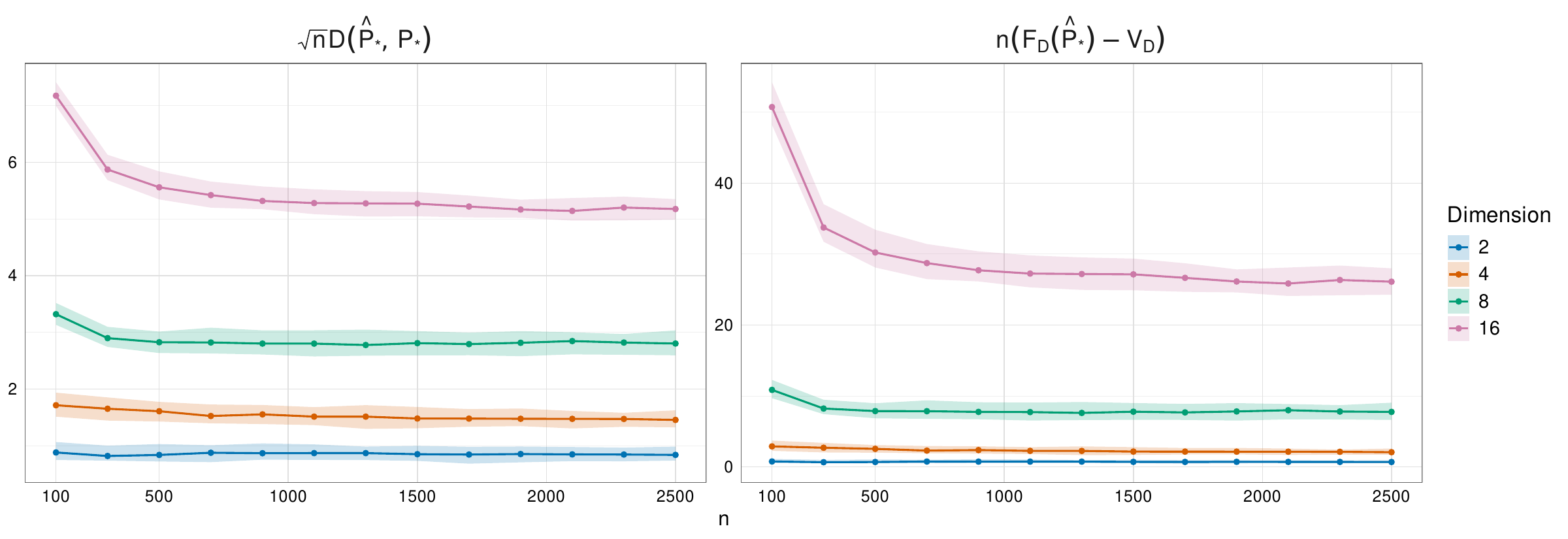}
\caption{Sampling variability of the estimated $D$-barycenter
in dimensions $d\in\{2,4,8,16\}$.
The left panel shows $\sqrt n\,D(\widehat P_\star,P_\star)$
and the right panel shows
$n\bigl(\mathcal F_D(\widehat P_\star)-V_D\bigr)$.
Lines represent medians and shaded bands span the interquartile range
over $100$ independent sampling replicates.}
\label{fig:rates}
\end{figure}

We repeat the sampling procedure independently $100$ times.
Figure~\ref{fig:rates} shows the medians and interquartile ranges of
\(
 \sqrt n\,D(\widehat P_\star,P_\star),
 \,
 n\bigl(\mathcal F_D(\widehat P_\star)-V_D\bigr),
\)
using the exact spectral solution as the population reference.
The scaled errors approximately stabilize as $n$ increases,
consistent with the rates in Corollary~\ref{cor:barycenter-rate}.
For these population inputs, the scaled errors are larger
in higher dimensions.

\section{Discussion}
 The practical contribution is a computable distributional average that remains within the elliptical model while allowing covariance and radial shape to vary. The pairwise Wasserstein problem has a finer spectral description: Ansari and R\"uschendorf \cite{AnsariRuschendorf2026} reduce its residual Bures-aligned term to transport between spectral block radii and derive sharper lower and upper bounds. We deliberately retain the elementary common-direction coupling because its separable cost defines the metric $D$ and yields a tractable Fr\'echet problem. The main contributions are therefore the metric and singular-covariance extensions, the finite-dimensional concave barycenter reduction, the optimization error bounds, and the transfer of input estimation rates to the barycenter.

Several distinctions remain essential. A small surrogate bound controls
a Wasserstein objective, not necessarily the distance to a Wasserstein
minimizer. The estimator targets a $D$-barycenter, with a quantified
approximation to the constrained Wasserstein target. Root-$n$ statistical
rates rely on radial regularity and fixed positive definite covariances;
Gaussian radii fall outside the stated $J_2$ condition. Singular laws are
well defined at the population level, but recovering their ambient radial
generators from samples is a different inverse problem. These qualifications
identify the method's scope rather than being numerical inconveniences.

Natural next steps include inference for fitted barycenters, sharper
distribution-specific rates outside the $J_2$ class, and structured covariance
regularization when dimension grows with sample size. Applications should
also assess the suitability of an elliptical summary and the tightness of its
transport. The present results provide population, numerical,
and sampling guarantees for that assessment without presuming that the
elliptical restriction is appropriate for every data set.

\section*{Funding}
The  authors were supported by MCIN/AEI/10.13039/501100011033/FEDER, under grant agreement PID2024-162240NB-I00, by Department of
Education of the Junta de Castilla y León and FEDER Funds, 
grant CLU-2025-1-02- IMUVA,  and the European project ELDA (Grant Agreement No. 101309057), funded by the Horizon Europe program of the European Union. 

\section*{Statement on AI use}
During the preparation of this manuscript, the authors used
ChatGPT (OpenAI) for assistance with mathematical arguments,
bibliographic searches, code development, and language editing.
The authors take full responsibility for the content of the
manuscript, including all mathematical arguments, results,
and conclusions.

\bibliographystyle{plainnat}
\bibliography{references}

\end{document}